\documentclass[11pt,a4paper,reqno]{amsart}
\usepackage[T1]{fontenc}
\usepackage{lmodern,amssymb,booktabs,microtype}
\usepackage{tikz}
\usetikzlibrary{arrows.meta,calc}
\definecolor{traceink}{RGB}{23,73,96}
\tikzset{treeedge/.style={line width=.62pt,dash pattern=on 2.4pt off 1.9pt,black!78}}
\usepackage[a4paper,textwidth=154mm,textheight=235mm,headsep=7mm,centering]{geometry}
\usepackage[hidelinks,bookmarksnumbered=true]{hyperref}
\hypersetup{pdftitle={Bowditch's conjecture for the once-punctured torus},
 pdfauthor={Hu Tan, Yaomingyuan Zhang and Ying Zhang},
 pdfkeywords={Markoff maps, quasifuchsian space, Farey tree, Q-conditions}}

\newtheorem{theorem}{Theorem}[section]
\newtheorem{lemma}[theorem]{Lemma}
\newtheorem{proposition}[theorem]{Proposition}
\newtheorem{corollary}[theorem]{Corollary}
\theoremstyle{definition}
\newtheorem{definition}[theorem]{Definition}
\theoremstyle{remark}

\numberwithin{equation}{section}
\newcommand{\C}{\mathbb C}
\newcommand{\R}{\mathbb R}
\newcommand{\Z}{\mathbb Z}
\newcommand{\BQ}{\mathcal B}

\newcommand{\LL}{\mathcal T}
\newcommand{\Om}{\Omega}
\newcommand{\hy}{\mathcal X}
\renewcommand{\Re}{\operatorname{Re}}
\renewcommand{\Im}{\operatorname{Im}}
\DeclareMathOperator{\tr}{tr}
\DeclareMathOperator{\arsinh}{arsinh}
\newcommand{\chk}[1]{\textup{C#1}}
\newcommand{\sgn}{\operatorname{sgn}}
\newcommand{\dd}{\mathrm d}

\newcommand{\bk}[1]{\overline{#1}}
\allowdisplaybreaks[1]
\makeatletter
\renewcommand{\@settitle}{\begin{center}\large\bfseries\@title\end{center}}
\makeatother
\title[Bowditch's conjecture for the once-punctured torus]
{\Large Bowditch's conjecture for the once-punctured torus}
\author{Hu Tan}
\address[Hu Tan]{Academy of Mathematics and Systems Science, Chinese Academy of Sciences,
55 Zhongguancun East Road, Beijing 100190, China}
\email{tanhu2020@amss.ac.cn}
\author{Yaomingyuan Zhang}
\address[Yaomingyuan Zhang]{School of Mathematical Sciences, Soochow University,
1 Shizi Street, Suzhou 215006, China}
\email{zhangymy96@sina.com}
\author{Ying Zhang}
\address[Ying Zhang]{School of Mathematical Sciences, Soochow University,
1 Shizi Street, Suzhou 215006, China}
\email{yzhang@suda.edu.cn}

\begin{document}

\begin{abstract}
We give a computer-assisted proof of Bowditch's Conjecture~A for
the once-punctured torus. Among $\mathrm{SL}_2(\C)$ representations
with commutator trace $-2$, the two Q-conditions on simple closed
curves characterize the quasifuchsian representations. We prove that
each component of the Q-locus contains a real character. To this end
we associate a line in the dual Farey tree to each simple curve whose
trace has modulus at most two. We minimize the diameter of this
family, allowing its members to change along the segment joining two
extremal lines. A maximum principle for trace differentials reduces
the construction of a deformation to estimates at the two ends.
Thirteen local inequalities and configuration bounds are verified
by interval arithmetic.
\end{abstract}
\maketitle

\section{Introduction}\label{introduction}

Bowditch \cite[Conjecture~A]{B} conjectured that the traces of
simple closed curves suffice to recognize a quasifuchsian
punctured-torus group. His criterion asks which traces lie in
a real interval and how many lie in a complex disk. We prove
the conjecture without assuming discreteness or faithfulness.

Let $S$ be a once-punctured torus and let $\Om$ be the set of
unoriented free homotopy classes of essential nonperipheral simple
closed curves on $S$. Choose generators $a,b$ of $\pi_1 S$ such that
$[a,b]$ represents the puncture up to inversion. Throughout the paper
we consider representations
\[
 \rho\colon\pi_1 S\longrightarrow\mathrm{SL}_2(\C),
 \qquad \tr\rho([a,b])=-2.
\]
We call $\rho$ quasifuchsian if its projection to
$\mathrm{PSL}_2(\C)$ is a marked quasifuchsian punctured-torus
group, including the Fuchsian case.

\begin{theorem}[Bowditch's Conjecture A]\label{main}
The representation $\rho$ is quasifuchsian if and only if both of the following conditions hold.
\begin{enumerate}
\item[\textup{(Q1)}] For every $V\in\Om$ one has $\tr\rho(V)\notin[-2,2]$.
\item[\textup{(Q2)}] Only finitely many $V\in\Om$ satisfy $|\tr\rho(V)|\le2$.
\end{enumerate}
\end{theorem}

Condition \textup{(Q1)} says that every curve in $\Om$ has
loxodromic image. A loxodromic element of $\mathrm{SL}_2(\C)$
can have trace of arbitrarily small modulus. Condition
\textup{(Q2)} allows finitely many curves with trace in the closed
disk of radius two, with no prescribed bound on their number.

\subsection{The component problem}
Three curves that intersect pairwise once form a Farey triangle.
Writing $x,y,z$ for their half-traces, the relative character surface
and the change of coordinate across the edge opposite $z$ are given by
\begin{equation}\label{eq}
 \hy=\{(x,y,z)\in\C^3:x^2+y^2+z^2=2xyz\},
 \qquad z^*=2xy-z.
\end{equation}
Successive flips give a Markoff map $\phi\colon\Om\to\C$ with
$2\phi(V)=\tr\rho(V)$. We write $\BQ$ for the locus in $\hy$
defined by the two Q-conditions. Changing the signs of the two
generators gives an action of $\Gamma\simeq(\Z/2\Z)^2$ on $\BQ$.

Bowditch identified the quasifuchsian space with the component of
$\BQ/\Gamma$ containing the Fuchsian characters \cite[Theorem~4]{B}.
The conjecture therefore asks whether $\BQ/\Gamma$ is connected.
We work on $\hy$ itself, where the half-traces are single-valued.

\begin{theorem}\label{red}
Every connected component of $\BQ$ contains a real Markoff map.
\end{theorem}

\begin{proof}[Proof of Theorem~\ref{main} assuming Theorem~\ref{red}]
Let $q\colon\BQ\to\BQ/\Gamma$ be the quotient map.
Write $\mathcal C_0$ for the component containing $q(3/2,3/2,3/2)$.
By Bowditch's Theorem~4 \cite{B}, the quasifuchsian locus is
$q^{-1}(\mathcal C_0)$. Every real point of $\BQ$ maps into
$\mathcal C_0$ by Lemma~\ref{real}. By Theorem~\ref{red} the image of
each component of $\BQ$ meets $\mathcal C_0$ and hence is contained
in it. Thus $q^{-1}(\mathcal C_0)=\BQ$.
\end{proof}

\subsection{Simple traces and the Q-conditions}
The component problem has its origin in a summation formula.
For a complete finite-area hyperbolic metric on $S$, McShane's
identity \cite{McT,Mc} reads
\[
 \sum_{V\in\Om}\frac{1}{1+\exp\ell(V)}=\frac12,
\]
where $\ell(V)$ is the length of the geodesic in the class $V$.
The relation $|\tr\rho(V)|=2\cosh(\ell(V)/2)$ suggests replacing
the summand by a function of the trace. Indeed, if
\[
 h(w)=\frac12\left(1-\sqrt{1-4/w^2}\right),
 \qquad w\in\C\setminus[-2,2],
\]
with the square root tending to $1$ at infinity, then
$h(\pm2\cosh(\ell/2))=(1+e^\ell)^{-1}$ for $\ell>0$.
Bowditch gave a proof using the tree of real Markoff triples
\cite{B96}. For complex characters satisfying the Q-conditions he
proved Fibonacci growth of the positive part of the logarithm of
the trace modulus and the absolutely convergent identity
\cite[Theorems~2 and~3]{B}
\[
 \sum_{V\in\Om}h(2\phi(V))=\frac12.
\]
Both conclusions hold on every component of $\BQ$. In particular,
the identity takes the same value on any putative component
disjoint from the real locus.

Tan, Wong and Zhang extended the identity to relative character
varieties and studied the properly discontinuous action of the
mapping class group on the Q-locus \cite{TWZ,TWZc}. Their work on
end invariants \cite[Theorem~1.3]{Ends} singles out a closely
related condition. A character has no end invariants precisely
when it satisfies \textup{(Q2)} and the variant of \textup{(Q1)}
with $(-2,2)$ in place of $[-2,2]$. The distinction matters in a
limiting argument. Even when all but finitely many traces stay
outside the disk, a trace among the exceptions may tend to $2$ or
$-2$. In Section~\ref{global} we introduce a function that excludes
these limits at the two ends of a segment.

There is also a geometric interpretation of the conjecture.
For discrete faithful punctured-torus groups, Minsky's
classification \cite{Min} describes a group by its end invariants.
For general representations of a free group, Minsky's condition
of primitive stability \cite{PS} requires an equivariant orbit map
to take the axes of all primitive elements to uniform
quasigeodesics. In rank two, primitive conjugacy classes up to
inversion correspond to the curves in $\Om$. Following Lupi's
work in the real case \cite{Lupi}, Lee and Xu \cite{LX} and,
independently, Series \cite{S1,S} proved the equivalence of
primitive stability and the Q-conditions for rank-two
representations into $\mathrm{PSL}_2(\C)$. Schlich \cite{Sch}
proved a metric version for actions on geodesic Gromov-hyperbolic
visibility spaces. See also \cite[Section~5.4]{CMS}.
Theorem~\ref{main} thus identifies primitive stability with
quasifuchsianity on the relative surface considered here.

\subsection{A change in the set of small traces}
Call a label $V\in\Om$ \emph{weak} if $|\phi(V)|\le1$, and
denote the set of such labels by $W(\phi)$. When this set is empty
there is a direct path to a real character (Lemma~\ref{real}).
It is tempting to try to remove weak labels one at a time.
The following example illustrates the difficulty with counting them.

Let $X,Y,Z$ be the labels of a triangle, with values $x,y,z$.
Consider the curve on $\hy$ given near $x_0$ by
\begin{equation}\label{eq:slice}
 y=z,\qquad y^2=\frac{x^2}{2(x-1)},\qquad
 x_0=\frac{7+i\sqrt{15}}8 .
\end{equation}
Either local choice of the square root will do. At $x=x_0$ we
have $y^2=(11-3i\sqrt{15})/16$. All three values are nonreal and
have modulus one. The three flips satisfy
\[
 |2yz-x|^2=4,\qquad |2xz-y|^2=|2xy-z|^2=\frac32.
\]
Thereafter each outward flip retains the preceding maximum and
another value of modulus at least one. The inequality
$|2FG-C|\ge2|F||G|-|C|$ gives strict growth by induction.
Thus this point belongs to $\BQ$ and its only weak labels are
$X,Y,Z$. Lemma~\ref{growth} and Corollary~\ref{openness} give a
neighbourhood in $\BQ$ in which no other label is weak.

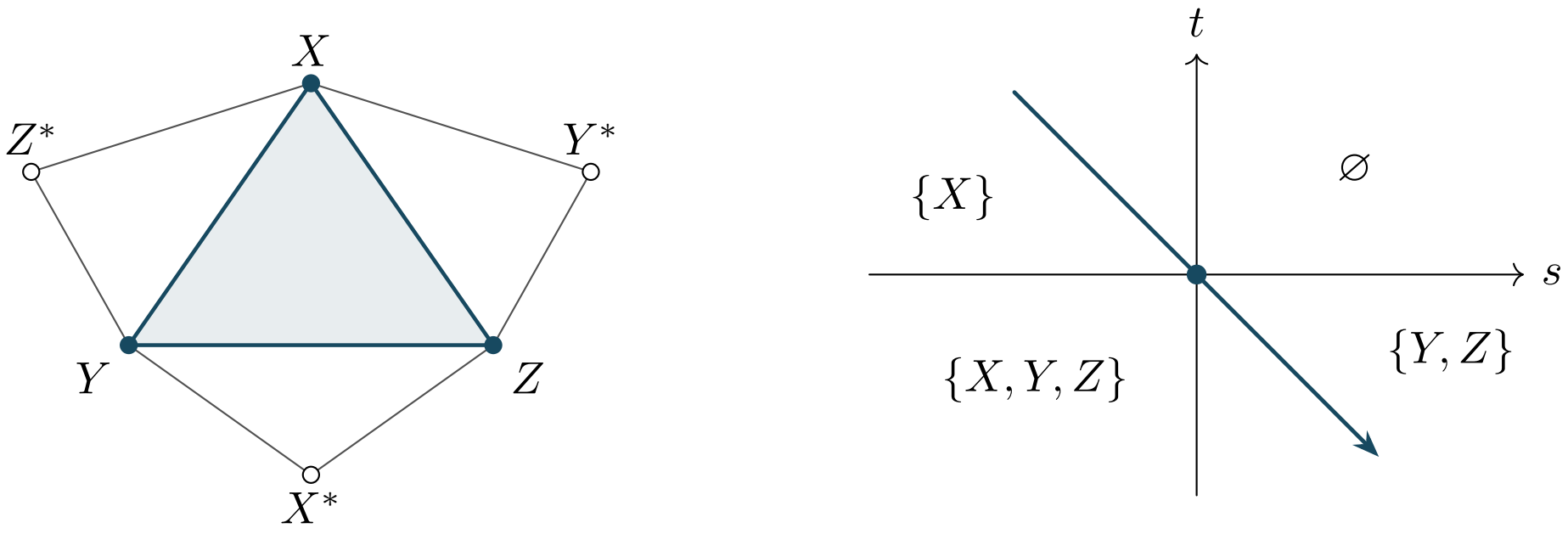
\begin{figure}[tbp]
\centering
\begin{tikzpicture}[x=1cm,y=1cm,font=\small,line join=round,line cap=round]
\begin{scope}[xshift=-35mm,yshift=-3.5mm]
  \coordinate (X) at (0,1.24);
  \coordinate (Y) at (-1.42,-.80);
  \coordinate (Z) at (1.42,-.80);
  \coordinate (XF) at (0,-1.81);
  \coordinate (YF) at (2.18,.55);
  \coordinate (ZF) at (-2.18,.55);
  \fill[traceink!10] (X)--(Y)--(Z)--cycle;
  \draw[thin,black!68] (XF)--(Y)--(ZF)--(X)--(YF)--(Z)--cycle;
  \draw[traceink,line width=.86pt] (X)--(Y)--(Z)--cycle;
  \foreach \p in {X,Y,Z} \fill[traceink] (\p) circle (2pt);
  \foreach \p in {XF,YF,ZF} \draw[fill=white] (\p) circle (1.8pt);
  \node[above] at (X) {$X$};
  \node[below left] at (Y) {$Y$};
  \node[below right] at (Z) {$Z$};
  \node[below] at (XF) {$X^*$};
  \node[above] at (YF) {$Y^*$};
  \node[above] at (ZF) {$Z^*$};
\end{scope}
\begin{scope}[xshift=34mm,yshift=-6mm]
  \draw[->,thin] (-2.55,0)--(2.55,0) node[right] {$s$};
  \draw[->,thin] (0,-1.72)--(0,1.72) node[above] {$t$};
  \draw[traceink, line width=.9pt,-{Stealth[length=2.1mm]}] (-1.42,1.42)--(1.42,-1.42);
  \fill[traceink] (0,0) circle (2.2pt);
  \node at (-1.90,.60) {$\{X\}$};
  \node at (1.23,.82) {$\varnothing$};
  \node at (-1.26,-.82) {$\{X,Y,Z\}$};
  \node at (1.98,-.60) {$\{Y,Z\}$};
\end{scope}
\end{tikzpicture}
\caption{The three flips of $XYZ$ (left) and the weak sets on
the slice \eqref{eq:slice} near $x_0$ (right). The arrow follows
$t=-s$ with $s$ increasing. All three labels are weak at the
crossing.}
\label{fig:slice}
\end{figure}

On the curve \eqref{eq:slice} take real coordinates
$s=|x|^2-1$ and $t=|y|^2-1$. Indeed,
$|x-1|=(1+s)/(2(1+t))$, and the distances to $0$ and $1$
determine $x$ smoothly near the nonreal point $x_0$.
As $s$ increases along $t=-s$, the weak set changes from
$\{X\}$ to $\{X,Y,Z\}$ and then to $\{Y,Z\}$
(Figure~\ref{fig:slice}). Removing $X$ can therefore increase
the number of weak labels. All the labels involved in this
change still lie in a single triangle.

\subsection{The deformation argument}
The example suggests keeping track of where the weak labels lie.
The triangles containing a fixed label $V$ form a line $L_V$ in
the dual Farey tree. Among maps in a given component with no
half-trace of modulus one, we minimize
\[
 D(W)=\max_{A,B\in W}d(L_A,L_B)
\]
and then $|W|$, with $D(\varnothing)=0$. If $D(W)>0$, the
segment joining two extremal lines meets every weak line.
Deleting an end triangle removes just one label from the segment.
Thus, to contradict minimality, it suffices to remove
one end label and keep all new weak lines incident to the original
segment. The number of weak labels along its interior is immaterial.

Fixing the segment and its ends $A,B$, we maximize
$|\Re\phi(A)|+|\Re\phi(B)|$ subject to a bound that keeps both
ends away from parabolics. At a limiting map we seek a single
tangent vector that increases this sum and simultaneously increases
the modulus of every half-trace on the unit circle off the segment.
Such a vector would either improve the supremum or allow an end
label to leave the disk.

The key to finding this vector is that the two ends can be treated
independently. A maximum principle bounds the speeds at the joints
of the segment in terms of two endpoint differentials, with constants
independent of its length. The estimates at either end hold for the
full range of velocities allowed by this bound at the other end.
When $D(W)=0$, all weak labels belong to one triangle. Here we
sometimes mark an additional label on the unit circle to obtain
a configuration to which the same estimates apply.

Section~\ref{foundation} establishes the basic properties of
Markoff maps. Section~\ref{global} proves Theorem~\ref{red} from
the local deformation proposition by maximizing a function of the
end labels. Section~\ref{mechanism} reduces that proposition to
the endpoint estimates and treats the case of a single triangle.

The estimates begin with a uniform lower bound on simple traces.
Bowditch \cite[Theorem~5.5]{B} showed that a sufficiently small
trace excludes a character from the Q-locus. Ng and Tan
\cite[Theorem~1.1]{NT} gave the explicit threshold $1/2$ for
the full trace, and Yamamoto \cite{Y} sketched an argument for
the threshold $1$. We obtain $|2\phi(V)|\ge\sqrt{8/3}$ on the
closure of $\BQ$ in the usual topology of $\hy$ by examining
the neighbours of a label
of least modulus and the first flips across consecutive neighbours
(Lemma~\ref{floor}). Sections~\ref{fans} and~\ref{geom} use this
bound to describe the possible configurations. The maximum
principle and the endpoint estimates occupy
Sections~\ref{speed} and~\ref{ends}, respectively.
Appendix~\ref{cert} gives the interval verification of the thirteen
local bounds listed in Table~\ref{tab:checks}.

\section{Markoff maps and the real locus}\label{foundation}

\subsection{Trace coordinates}
The slope of a simple curve identifies $\Om$ with the vertices of
the Farey tessellation. To see this, fill the puncture and identify
the torus with $\R^2/\Z^2$. An essential simple curve cuts the
torus into an annulus and represents a primitive vector up to sign.
An ambient isotopy to a straight representative can be made to
fix the puncture by composing at each time with a translation.
Parallel straight representatives missing the puncture are isotopic
in its complement. The geometric intersection number is the
absolute determinant of the two primitive vectors, since straight
representatives attain the lower bound from algebraic intersection.

Call two labels \emph{neighbours} if their curves intersect once.
Smoothing the intersection in the two possible ways gives the
two labels completing the edge to a triangle. Their vectors are
the sum and the difference of the original vectors. The dual graph
$\LL$ of the tessellation is a trivalent tree. Indeed, local
finiteness in the interior gives connectedness, and every side
separates the disk. The triangles through a label $V$ form a
bi-infinite geodesic $L_V$ in $\LL$, as is clear on sending $V$
to $\infty$.

Let $A,B$ be the images under $\rho$ of a basis represented by curves
meeting once. Write $a,b,c$ for the traces of $A,B,AB$, respectively.
Cayley--Hamilton gives $\tr(AB^{-1})=ab-c$. Applying the same identity
to $AB,BA$ gives
\[
 \tr(ABA^{-1}B^{-1})=c^2-\tr(A^2B^2)=a^2+b^2+c^2-abc-2.
\]
In half-traces this is \eqref{eq}. Each flip is a polynomial involution.
Since $\LL$ is a tree and the triangles containing a given label form
a line, an initial triple determines the values at all labels uniquely.

We use $V$ for both a label and its value $\phi(V)$ when the map is
understood. The origin fails \textup{(Q1)}. Away from the origin $\hy$
is smooth and every label is a holomorphic submersion. For example,
the two equations $y=xz$ and $z=xy$ for the vanishing of the partial
derivatives in $y,z$ force the origin in \eqref{eq}. The signs of two
neighbours may be chosen independently. All further signs follow
from the recursion. Both these sign changes and complex conjugation
preserve the Q-conditions.

\subsection{Fans and growth}
A label is called \emph{loxodromic} if its value lies outside $[-1,1]$
and \emph{parabolic} if it has value $\pm1$. The neighbours of $C$ in
their natural order form its \emph{fan} $(F_j)_{j\in\Z}$. When $C$ is
loxodromic, write $C=\cosh u$ with $\Re u>0$. The recurrence
$F_{j+1}=2CF_j-F_{j-1}$ and \eqref{eq} yield
\begin{equation}\label{exp}
 F_j=Ae^{ju}+Be^{-ju}=\pm\coth u\cosh(z+ju),\qquad
 4AB=C^2/(C^2-1).
\end{equation}
Here $z\in\C$ and the sign is common to the fan. Absorbing this sign
and a translation by $i\pi/2$ into the parameter gives the equivalent
form $F_j=i\coth u\sinh((j-p)u)$ for some $p\in\C$.

Put $W(\phi)=\{V\in\Om:|\phi(V)|\le1\}$. A map is \emph{strict} if
no label has modulus one. Connectivity of a set of labels refers to
the induced Farey graph. An exterior neighbour of a set lies outside
the set and is adjacent to one of its members.

\begin{lemma}[Growth]\label{growth}
Let $E$ be a nonempty finite connected set of nonparabolic weak labels of a Markoff map. Suppose that every exterior neighbour of $E$ has modulus at least one. Then every weak label outside $E$ is adjacent to $E$. In particular, if all the exterior neighbours have modulus strictly greater than one, $E$ is the full weak set.

At a point of $\BQ$ with nonempty weak set, this set is connected and contains $W(\psi)$ for every $\psi$ in a sufficiently small neighbourhood of the given map.
\end{lemma}
\begin{proof}
The union of the lines of $E$ is a subtree. A first edge leaving it replaces $C\in E$ across two exterior neighbours $F,G$. The new value satisfies
\[
 |2FG-C|\ge 2|F||G|-|C|\ge\max(|F|,|G|).
\]
Equality with the maximum requires $|C|=|F|=|G|=1$ and $FG=C$. Equation~\eqref{eq} then gives $F^{-2}+G^{-2}=1$. The two summands have modulus one and are conjugate, so $C^2=1$, a contradiction. At each subsequent outward step one retained value is the preceding new maximum, the other has modulus at least one and the discarded value has smaller modulus than that maximum. The same inequality gives strict growth. All labels occurring on the subtree are in $E$ or adjacent to $E$. This proves the first assertion using only the neighbour inequalities and the recursion.

For $\phi\in\BQ$ with $W(\phi)\ne\varnothing$, let $E$ be a connected component of $W(\phi)$. This component is finite by (Q2), has no parabolic by (Q1), and all its exterior neighbours have modulus greater than one. The first assertion proves connectedness.

For the last assertion, the tails of each fan centred in $E$
diverge locally uniformly. Both coefficients in \eqref{exp} are
nonzero and $\Re u>0$. Hence on a sufficiently small closed
neighbourhood the moduli admit a common lower bound
$c e^{|j|\lambda}-M e^{-|j|\lambda}$ with $c,\lambda>0$.
It remains to control finitely many exterior neighbours. Shrinking
the neighbourhood, we can keep all exterior moduli above $1+\delta$
and all moduli in $E$ below $1+\delta$ for some $\delta>0$.
The first outward flip still exceeds both retained values in
modulus, so induction excludes new weak labels. The same uniform
bound on the tails holds for any finite collection of loxodromic
centres, even at a limit point outside $\BQ$.
\end{proof}

\subsection{The real locus}
The case in which all simple traces have modulus greater than two was previously considered by Button 
\cite[Section 4.3]{Button}, who established a trace reduction procedure and related the quasifuchsianity of the resulting fundamental domain to the density of cusp groups. We give a direct algebraic proof of the required deformation and openness statements.

\begin{lemma}\label{real}
The set of maps with $W=\varnothing$ is open and each of its points
can be joined within this set to a real map. The image of the nonzero
real locus in $\BQ/\Gamma$ is connected.
\end{lemma}
\begin{proof}
Suppose $W=\varnothing$. We first find a triangle at which no
flip decreases the modulus of the entry it replaces. Otherwise we
could successively choose decreasing flips forever. Denote the
next two entries to be flipped by $x,y$ and the third by $z$.
Since $|2yz-x|<|x|$, we have $\Re(x/(yz))>1$, whence
\[
 |x|>|yz|>\max(|y|,|z|),\qquad |y|>|x^*z|.
\]
Thus the successive discarded moduli decrease to some $M\ge1$.
As $|x|,|y|\to M$, the inequality $1<|z|<|x|/|y|$ gives
$|z|\to1$. The quotient $x/(yz)$ has real part greater than one
and modulus tending to one, so it tends to one. The same holds
for $x^*/(yz)=2-x/(yz)$ and, by shifting one step, for
$y/(x^*z)$. Multiplying the last two quotients gives $z^2\to1$.
But then $xx^*-y^2\to0$, contradicting $xx^*-y^2=z^2$.

At that triangle put $a=x/(2yz)$ and cyclically $b,c$. Then
$a+b+c=1$, $\Re a,\Re b,\Re c\le1/2$, and $4bc=1/x^2$ cyclically.
The real parts are nonnegative since they sum to one. A zero would force the other two
to have real part $1/2$ and hence $|bc|\ge1/4$ after permutation, contradicting $|x|>1$.
Replace each coordinate by its real part plus $it$ times its imaginary
part, $1\ge t\ge0$. Lift continuously by the square roots for $x,y$
and $z=2cxy$. All three moduli remain above one. Each first flip
satisfies $|x^*|\ge|x|$ and $|x^*|\ge|yz|>\max(|y|,|z|)$.
Outward growth finishes the path to a real map.
At the initial map the inequalities comparing each first flip to the
two retained entries are strict. They persist in a neighbourhood,
which proves openness there as well.

Finally, every nonzero real triple may be signed positively since
$xyz>0$. Its $a,b,c$ above are positive and sum to one. Join them by
a straight segment to $(1/3,1/3,1/3)$ and lift positively as before.
At any point of this path each of $4ab,4bc,4ca$ is strictly below one.
Each flip preserves reality and positivity by $xx^*=y^2+z^2$,
so the same applies in every triangle. The path stays in $\BQ$ and
ends at $(3/2,3/2,3/2)$.
\end{proof}

\begin{corollary}\label{openness}
The Q-locus is open in $\hy$, and strict maps are dense in $\BQ$.
\end{corollary}
\begin{proof}
Lemma~\ref{real} gives the assertion where $W$ is empty.
Otherwise Lemma~\ref{growth} excludes new weak labels in a neighbourhood,
and the finitely many old weak labels remain loxodromic there after
shrinking the neighbourhood. The unit-modulus locus of each of these
labels is a real hypersurface by submersivity. Their finite union
has empty interior.
\end{proof}

\section{The component theorem}\label{global}

The proof has two ingredients. A shortest segment in the tree
specifies which unit-modulus constraints a deformation must respect.
An extremum on the character surface then allows us to work with
a tangent vector at a single limiting map.

\subsection{Marked sets}
All closures are taken in the usual topology of $\hy$. Along a convergent sequence with
constant weak set, additional labels can reach the unit circle at
the limit. We retain the original labels as a marking.

\begin{definition}\label{marking}
A \emph{marking} of $\phi\in\bk\BQ$ is a nonempty finite connected
set $E\subset\Om$ such that
\[
 \{V:|\phi(V)|<1\}\subseteq E\subseteq W(\phi).
\]
A label $G\notin E$ of modulus one is a \emph{contact}. A real
tangent vector $\xi$ at $\phi$ \emph{opens} $G$ if
$\Re(\bar G G')>0$, where a prime denotes differentiation along $\xi$.
\end{definition}

For a finite set $E$ put
\[
 D(E)=\max_{V,V'\in E}d_{\LL}(L_V,L_{V'}),\qquad D(\varnothing)=0,
\]
giving each edge of $\LL$ length one. Then $D(E)=0$ if and only if $E$
is contained in a Farey triangle. Indeed, a finite family of pairwise
intersecting subtrees has a common vertex. To see this, root the tree
and choose a subtree whose nearest point to the root is farthest from
the root. The path to any intersection with this subtree shows that
its nearest point belongs to every other subtree.

\begin{figure}[tbp]
\centering
\begin{tikzpicture}[x=1cm,y=1cm,font=\small,line join=round,line cap=round]
 \coordinate (X) at (0,3.12);
 \foreach \j/\x/\y in {0/-5.38/1.32,1/-3.55/.48,2/-1.27/0,3/1.27/0,4/3.55/.48,5/5.38/1.32}
   \coordinate (V\j) at (\x,\y);
 \fill[traceink!10] (X)--(V1)--(V2)--(V3)--(V4)--cycle;
 \draw[thin] (V0)--(V1)--(V2)--(V3)--(V4)--(V5);
 \foreach \j in {0,...,5} \draw[thin] (X)--(V\j);
 \foreach \j/\x/\y in {0/-3.60/1.28,1/-1.89/1.05,2/0/.94,3/1.89/1.05,4/3.60/1.28}
   \coordinate (D\j) at (\x,\y);
 \draw[treeedge] (-4.59,2.18)--(D0)--(-4.01,.27);
 \draw[treeedge] (4.59,2.18)--(D4)--(4.01,.27);
 \node[above] at (-4.59,2.18) {$L_A$};
 \node[above] at (4.59,2.18) {$L_B$};
 \draw[traceink,line width=1.15pt] (D0)--(D1)--(D2)--(D3)--(D4);
 \foreach \j in {0,...,4} {
  \fill[traceink] ($(D\j)+(-1.65pt,-1.65pt)$) rectangle ($(D\j)+(1.65pt,1.65pt)$);
 }
 \foreach \j in {1,2,3} \node[above=1.3pt,inner sep=1.4pt] at (D\j) {$\Delta_{\j}$};
 \node[above right=1.1pt,inner sep=1.3pt] at (D0) {$\Delta_0$};
 \node[above left=1.1pt,inner sep=1.3pt] at (D4) {$\Delta_4$};
 \foreach \p in {X,V0,V1,V4,V5} \fill (\p) circle (2.15pt);
 \foreach \p in {V2,V3} \draw[fill=white,line width=.62pt] (\p) circle (2.05pt);
 \node[above] at (X) {$X$};
 \node[left] at (V0) {$A$};
 \node[right] at (V5) {$B$};
 \foreach \j/\k in {1/0,2/1,3/2,4/3} \node[below] at (V\j) {$F_{\k}$};
\end{tikzpicture}
\caption{The squares trace the segment $T$ from $L_A$ to $L_B$.
Filled circles denote $E$ and open circles $U\setminus E$. If $A$
is removed, $\Delta_1,\ldots,\Delta_4$ still meet the lines of
all labels in $U\setminus\{A\}$, including $F_1$ and $F_2$.}
\label{fig:path}
\end{figure}
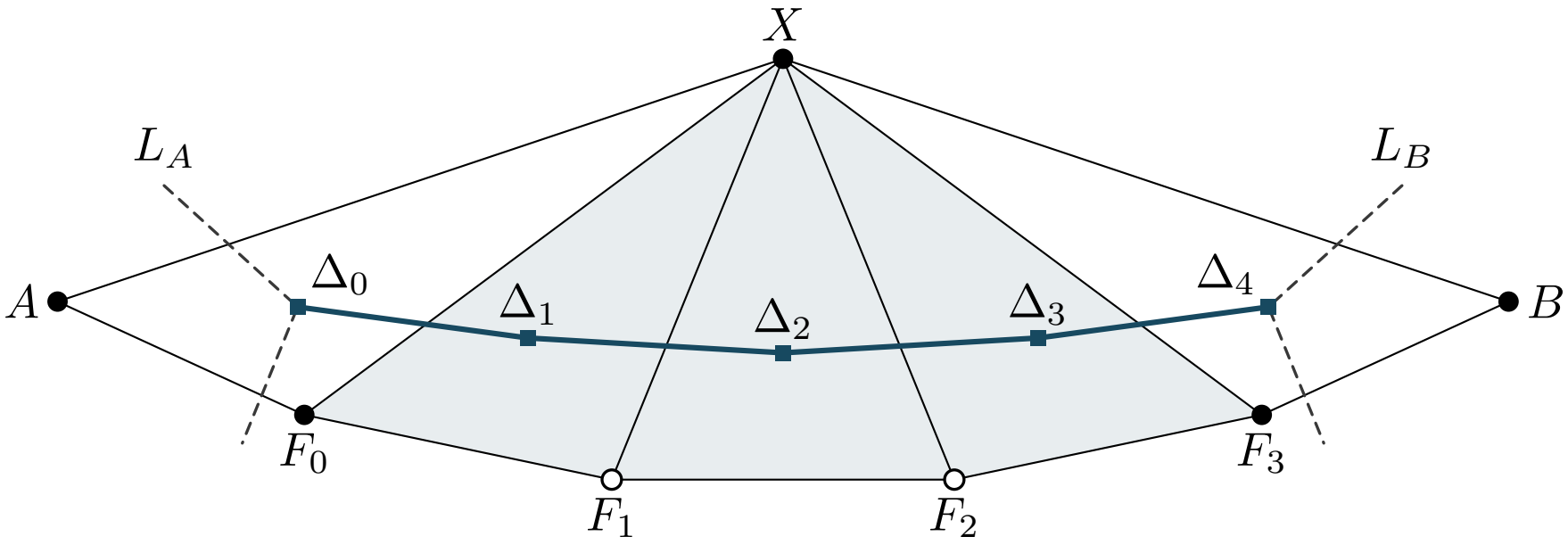

If $D=D(E)>0$, choose $A,B\in E$ realizing $D$ and let $T$ be the
shortest segment from $L_A$ to $L_B$. Denote by $U(T)$ the labels
occurring in the triangles of $T$. Define
\begin{equation}\label{sets}
 (P,U)=
 \begin{cases}
   (\{A,B\},U(T)),&D>0,\\
   (E,E),&D=0.
 \end{cases}
\end{equation}
For a marking, Lemma~\ref{trans} supplies a segment of length $D$
meeting every marked line when $D>0$. It must contain the shortest
path between $L_A$ and $L_B$ and therefore coincides with $T$.
In particular, $T$ is independent of the extremal pair and
$E\subseteq U$. The labels $A,B$ occur only in the first and last
triangles, respectively. Every other label in either end triangle
occurs also in the next triangle towards the interior. Thus
\begin{equation}\label{drop}
 E'\subseteq U,\quad P\not\subseteq E'
 \quad\Longrightarrow\quad
 (D(E'),|E'|)<_{\rm lex}(D(E),|E|).
\end{equation}
For $D>0$, delete the end triangle corresponding to a missing label
in $P$. The remaining segment meets all lines indexed by $E'$
(Figure~\ref{fig:path}). For $D=0$ the cardinality drops.

\subsection{A local deformation criterion}
Lemma~\ref{floor} shows that no label on $\bk\BQ$ lies in $(-1,1)$
and that every weak value admits a sign with positive real part.
We call this sign the \emph{positive lift}. For a nonparabolic weak
label $C$ write its positive lift as $C=\cosh u$, where
$u=\alpha+i\beta$, $\alpha>0$ and $|\beta|<\pi/2$. Let
\begin{equation}\label{bar}
 t=|u|,\qquad \zeta=\frac{i\pi}{u},\qquad
 b(C)=2|\Re\zeta|-\Im\zeta.
\end{equation}
Since $\sinh\alpha\le|\sin\beta|$, we have $\alpha<|\beta|$ and
\[
 \frac{\pi}{\sqrt2\,t}<b(C)<\frac{2\pi}{t}.
\]
An upper bound on $b$ therefore keeps $C$ away from the parabolic
locus. We use this particular function because a vertical velocity
$\zeta'=i$ gives $b'=-1$. The constraint $b(C)\le R$ will be
called \emph{active} at $C$ if $b(C)=R$.

\begin{proposition}[Local deformation]\label{local}
There exists $R_0>0$ with the following property. Let $E$ be a
marking at $\phi\in\bk\BQ$ and define $P,U$ by \eqref{sets}.
Suppose that no member of $P$ is parabolic. Then every member of $U$
is loxodromic. For each $R\ge R_0$ there is a tangent vector at $\phi$
such that, with $H_P=\sum_{C\in P}|\Re C|$,
\begin{equation}\label{target}
 \begin{aligned}
 H_P'&>0,\\
 b'(C)&<0 &&(C\in P,\ b(C)=R),\\
 (|G|^2)'&>0 &&(G\notin U,\ |G|=1).
 \end{aligned}
\end{equation}
\end{proposition}

The last inequality in \eqref{target} leaves the contacts in
$U\setminus E$ free to move in either direction. This is precisely
the freedom allowed by \eqref{drop}. The proposition applies to any
marking at $\phi$, whether or not it occurs as the full weak set of
a nearby strict map.

\subsection{The extremal argument}
\begin{proof}[Proof of Theorem~\ref{red} assuming Proposition~\ref{local}]
Let $\mathcal C$ be a component of $\BQ$. By Lemma~\ref{real} it
suffices to find $\phi\in\mathcal C$ with $W(\phi)=\varnothing$.
Suppose to the contrary that no such map exists. By
Corollary~\ref{openness} the component contains strict maps. Among
them choose $\phi_0$ minimizing $(D(W),|W|)$ in lexicographic order.
Fix $P,U$ from \eqref{sets} for the marking $W(\phi_0)$.

By minimality and \eqref{drop}, every strict map in $\mathcal C$
with $W\subseteq U$ satisfies $P\subseteq W$. We shall increase
$H_P$ while keeping the weak set in $U$. First choose $R>R_0$
larger than all initial values of $b$ on $P$ and put
\[
 \mathcal F_R=\{\phi\in\mathcal C:\ \phi\text{ is strict},\
   P\subseteq W(\phi)\subseteq U,\ b(C)<R\text{ for all }C\in P\}.
\]
The set $\mathcal F_R$ contains $\phi_0$, and $H_P$ is bounded on it.
Choose $\phi_n\in\mathcal F_R$ with
$H_P(\phi_n)\to\sup_{\mathcal F_R}H_P$. Passing to a subsequence, we
may assume $W(\phi_n)=E$ is constant. If $D>0$, the two end lines
force the same segment $T$ for $E$. If $D=0$, then $E=P=U$.

We claim that the sequence has a convergent subsequence after
possibly applying twists. If $|E|\ge2$, connectedness gives an
adjacent pair in $E$. The third coordinate is bounded by the monic
quadratic \eqref{eq}, so no change of coordinates is needed.
For $E=\{A\}$ we first translate each $A$-fan by an integer so that
$|\Re z|\le\alpha/2$ in \eqref{exp}. These translations are induced
by powers of the Dehn twist about $A$. Since
\[
 \frac{\pi}{\sqrt2 R}<t\le\sqrt{\arsinh(1)^2+\pi^2/4}<1.81,
\]
$|\sinh u|\ge\sin t$ is bounded away from zero. The inequality follows
from $\sin^2t-\sin^2\beta\le t^2-\beta^2\le\sinh^2\alpha$.
Formula~\eqref{exp} now bounds both neighbours of indices zero and
one. The translated maps therefore have a convergent subsequence.
They may lie in different components, but the translations preserve
$P,U,H_P$ and the constraint on $b(A)$.

Write $\psi_n$ for the resulting maps in either case and $p$ for their
limit. The set $E$ is a marking at $p$, since each label outside $E$
has limiting modulus at least one. The bound on $b$ excludes parabolics
in $P$. Let $\xi$ be the tangent given by Proposition~\ref{local} at
$p$. Extend $\xi$ as a constant vector in a coordinate ball about $p$.

After shrinking the ball, all labels in $U$ remain loxodromic.
The tails of their fans diverge locally uniformly by \eqref{exp}.
Hence only finitely many exterior neighbours of $U$ require
consideration. Those of modulus greater than one at $p$ remain so
on a smaller ball, while those of modulus one have strictly increasing
squared modulus along $\xi$ by \eqref{target}. On the same ball
$H_P'\ge c>0$, each $b(C)$ equal to $R$ at $p$ decreases, and the
remaining $b(C)$ for $C\in P$ stay below $R$.

There is an $\eta>0$ such that for all sufficiently large $n$ the
segment of velocity $\xi$ from $\psi_n$ remains in this ball for
time $\eta$. Let $\tau_n$ be the smaller of $\eta$ and the first
time a label in $P$ reaches modulus one, with the latter time taken
to be infinite if there is no such event. Every exterior neighbour
of $U$ has modulus greater than one throughout $[0,\tau_n]$.

Fix $C_0\in P$. At each time in this closed interval let $E_t$ be
the component of the weak labels in $U$ containing $C_0$. Its exterior
neighbours in $U$ have modulus greater than one by definition, and
those outside $U$ do so by the preceding argument. Lemma~\ref{growth}
gives $W=E_t$. Thus both Q-conditions hold throughout the segment,
including its endpoint. In the singleton case we pull each segment
back by the corresponding inverse twist. The resulting paths start at
$\phi_n$ and lie in $\mathcal C$.

If some label in $P$ reaches the unit circle, submersivity gives
nearby maps at which its modulus exceeds one. By
Lemma~\ref{growth} and Corollary~\ref{openness} we may choose such
a map strict and in $\mathcal C$, without introducing any new weak
label. This contradicts \eqref{drop}. Only one label has to leave
the disk, even if several reach its boundary simultaneously.

It follows that $\tau_n=\eta$ and every label of $P$ still has
modulus strictly less than one at the endpoint. The gain in $H_P$
is at least $c\eta$, so for large $n$ the terminal value exceeds
$\sup_{\mathcal F_R}H_P$. The strict inequalities on $P$ persist
under a small perturbation. Applying Lemma~\ref{growth} and
Corollary~\ref{openness} once more gives a strict map in
$\mathcal F_R$ with the same strict gain over the supremum, a
contradiction.
\end{proof}

\section{Proof of the local deformation proposition}\label{mechanism}

\subsection{Endpoint deformations}
We first describe how to prescribe a deformation at opposite ends
of a segment. In the graph of marked labels, triangles joined along
edges form polygonal blocks. A marked edge in no such triangle is a
\emph{bridge}. A vertex belonging to just one triangle of a polygon
is an \emph{ear}. A \emph{run} in a fan is a maximal interval of
marked neighbours. We call a marked centre with two runs a
\emph{joint}. At a joint each run has length at most two by
Lemma~\ref{fan}. Its \emph{input} is the single value or the
arithmetic mean of the two values, with signs determined by the
recursion about the positive lift of the centre.

When $D(E)>0$, the blocks lie in order along the segment $T$
of \eqref{sets} (Lemma~\ref{trans}). At each end we use the end
label itself as a coordinate, with one exception. If the terminal
block is a single triangle, its two free vertices contribute one
input at the joint. We use their mean as the endpoint function.
For instance, in Figure~\ref{fig:path} the inputs at $X$ are
$(A+F_0)/2$ and $(F_3+B)/2$.

The independence of the two endpoint velocities follows from
three local estimates. Across a shared edge the differential satisfies a strict contraction
estimate. At a joint the speed is at most $.6$ times the larger
input speed, while an intervening triangle contributes a factor
of at most $1.3$. Since $1.3\cdot.6<1$, the largest speed among
the functions in Proposition~\ref{coordinates} must occur at an
endpoint. In particular, a tangent fixing both endpoint functions
to first order vanishes. This gives local coordinates on the
surface and, together with Section~\ref{ends}, yields the following
proposition.

\begin{proposition}[Endpoint deformation]\label{tips}
Let $E$ be a marking of positive diameter. If the end labels $A,B$
are nonparabolic, all members of $E$ are nonparabolic. Moreover,
there is a tangent increasing $|\Re A|$ and $|\Re B|$, opening every
contact outside $U(T)$, and decreasing $b(C)$ at each
$C\in\{A,B\}$ for which $b(C)\ge 4\pi$.
\end{proposition}

For an isolated edge we need a conclusion that also applies when
one of its vertices is a parabolic contact. We prove the following
lemma in Section~\ref{edge}.

\begin{lemma}[Auxiliary neighbour]\label{aux}
Suppose $\{A,X\}$ is a marking and $A$ is nonparabolic. There is a
tangent increasing $|\Re A|$, decreasing $b(A)$ if $b(A)\ge4\pi$,
opening every unmarked contact in the $A$-fan and increasing $|X|$
if $|X|=1$. When $X$ is nonparabolic the same tangent has these
properties with $A$ and $X$ interchanged.
\end{lemma}

\subsection{The triangular case}
We first consider the deformation obtained by contracting the
imaginary parts in the coordinates used in Lemma~\ref{real}.

\begin{lemma}[Contraction in a marked triangle]\label{sink}
Suppose the marking consists of the three nonparabolic vertices
of a single Farey triangle. There is a tangent increasing the
absolute real parts of the three marks and the moduli of all
three flips.
\end{lemma}
\begin{proof}
Use half-traces $x,y,z$ and let
$a=x/(2yz)$, $b=y/(2zx)$, $c=z/(2xy)$, so $a+b+c=1$.
The flips are exterior, so $|x^*|\ge1\ge|x|$ and cyclically. These inequalities give $\Re a,\Re b,\Re c\le1/2$, hence all three
real parts are nonnegative.  Multiply the imaginary parts of $a,b,c$
by $t$, decreasing from $1$.  This defines a local path by
$x^2=1/(4bc)$ and its cyclic analogues, with the original signs.
The three moduli increase strictly to first order, since at least two
imaginary parts are nonzero.  Indeed a real nonnegative triple would
give $|bc|<1/4$, as $a\ne0$.  Every flip modulus also increases,
since $|x^*/x|^2=1+(1-2\Re a)/|a|^2$ is nondecreasing.

The real parts of the positive lifts increase strictly as well.
With $B=\arg b$, $C=\arg c$ in $[-\pi/2,\pi/2]$,
\[
 -2\frac{d\log|\Re x|}{d\log t}
 =1+\big(1-2\cos(B+C)\big)\cos(B-C)>0.
\]
Here $|\Re x|=|\cos((B+C)/2)|/(2\sqrt{|bc|})$ and $\dd B/\dd\log t=\sin B\cos B$, and likewise for $C$.
For $\cos(B+C)<0$ one has $|B-C|<\pi/2$.
Otherwise the coefficient of $\cos(B-C)$ belongs to $[-1,1]$,
and equality would require $B=C=0$. This would make all three coordinates real, already excluded.
\end{proof}

For a nonparabolic weak label we call $t<1/2$ the \emph{short} range
and $t\ge1/2$ the \emph{moderate} range. In its positive lift let
\begin{equation}\label{vel}
 v(C)=
 \begin{cases}
  -16u^2\sinh u/\pi,&t<1/2,\\
  1,&t\ge1/2.
 \end{cases}
\end{equation}
This velocity has modulus at most one and increases both $\Re C$
and $|C|$ by Section~\ref{ends}. For a temporary parabolic mark in
the next lemma we set $v(1)=1$.

\begin{lemma}\label{triangle}
There is a uniform $R_0\ge4\pi$ such that \eqref{target} holds for
every $R\ge R_0$ whenever $E$ consists of the three nonparabolic
vertices of a Farey triangle and $P=U=E$.
\end{lemma}
\begin{proof}
Write $E=\{X,Y,Z\}$. If $b(X)=R$, then $|u|<2\pi/R$.
Lemma~\ref{cusp} gives the required tangent for $X$ sufficiently
close to $1$ in the positive lift, with the other two barriers
uniformly bounded. By symmetry we may choose $R_0$ so that this
argument applies whenever any barrier is active.

Suppose then that no barrier is active. Every contact neighbours
a member of $E$ by Lemma~\ref{growth}. In each of the three fans,
the marked neighbours form a consecutive pair. The two positions
immediately outside this pair are flips of the triangle. We call
a contact at any other position in the fan \emph{distant}.
If there is no distant contact, Lemma~\ref{sink} applies.

Otherwise, after permuting the vertices and choosing the orientation
of the $X$-fan, we may write
\[
 F_{-1}=Y,\qquad F_0=Z,\qquad F_m=G,\qquad m\ge2,
\]
where $G$ is a nearest distant contact in this fan. For the
construction of the tangent, temporarily enlarge the marking to
$E_G=E\cup\{G\}$. The two inputs at $X$ are $M=(Y+Z)/2$ and $G$.
The segment from $L_Y$ to $L_G$ consists of the triangles
$(X,F_j,F_{j+1})$, $-1\le j<m$.
Choose $X$ positive and the common fan sign so that $\Re M\ge0$.
The terminal face estimate \chk{12} of Section~\ref{face} yields
$\Re Y,\Re Z>0$ and $d(Y),d(Z)>0.128$, where
$d(C)=\min(|C-1|,|C+1|)$.

The choice of $m$ excludes contacts at indices $2,\ldots,m-1$.
If $m>2$ and $|F_1|=1$, adjoining $F_1$ to $E_G$ would give a run
of length three and a second run at $X$, contrary to Lemma~\ref{fan}.
It remains to distinguish two cases, according to whether a contact
lies in the gap. In both cases we must increase the original sum
$H_P=|\Re X|+|\Re Y|+|\Re Z|$ and open every contact of $E$,
including any temporary mark.

\smallskip
\noindent\emph{Case~1. $|F_j|>1$ for $1\le j<m$.}
Prescribe $M'=1$ and $G'=v(G)$ in the positive lift of $G$,
transferring the sign back to the $X$-fan. By Lemma~\ref{joint}
these data define a tangent with $|X'|\le.6$. Thus
\[
 H_P'=2+\Re X'\ge 1.4,\qquad \Re(\bar G G')>0.
\]
Every remaining contact lies outside the segment for $E_G$ and
neighbours $Y$ or $G$ by Lemma~\ref{outside}. Estimate \chk{13}
opens the contacts at the far ear $Y$ for every $|G'|\le1$.
If $G$ is nonparabolic, the terminal bridge estimate of
Section~\ref{bridge} opens those at $G$.

Suppose $G$ is parabolic. The input calculation still applies with
$G'=1$ in its positive lift. By growth for the original triangle
every contact neighbours $X,Y$ or $Z$. In Farey coordinates
$X=\infty$, $F_j=j$, two integers at distance at least two have a
common neighbour other than $\infty$ only at distance two, and then
only the intervening integer. Indeed a neighbour $p/q$ of $j$ has
$|p-jq|=1$. As $|F_{m-1}|>1$, the only possible remaining contact
next to $G$ is $F_{m+1}$. Adjoining it to $E_G$ would put $G$ in a
terminal pair at $X$, forcing $d(G)>.128$ by \chk{12}. This contradicts
parabolicity.

\smallskip
\noindent\emph{Case~2. $m=2$ and $|F_1|=1$.}
Put $g=F_1$. The contact $g$ is now on the segment for $E_G$,
so an estimate for exterior contacts alone would leave it
uncontrolled. Replace $E_G$ by $E_g=E\cup\{g\}$, as shown in
Figure~\ref{fig:marks}. The two triangles $YXZ$ and $gXZ$ have
end labels $Y,g$, and $G$ is now exterior.

The label $Y$ is moderate by \chk{12} for $E_G$. The label $g$
has three consecutive weak neighbours $Z,X,G$ and is therefore
moderate by Lemma~\ref{fan}. In the lift already chosen,
\chk{09} gives $\Re Y,\Re g\ge 0.75$. Proposition~\ref{coordinates}
allows us to prescribe $Y'=g'=1$. This opens $g$ directly and,
by \chk{10}, opens all exterior contacts of $E_g$, including $G$.

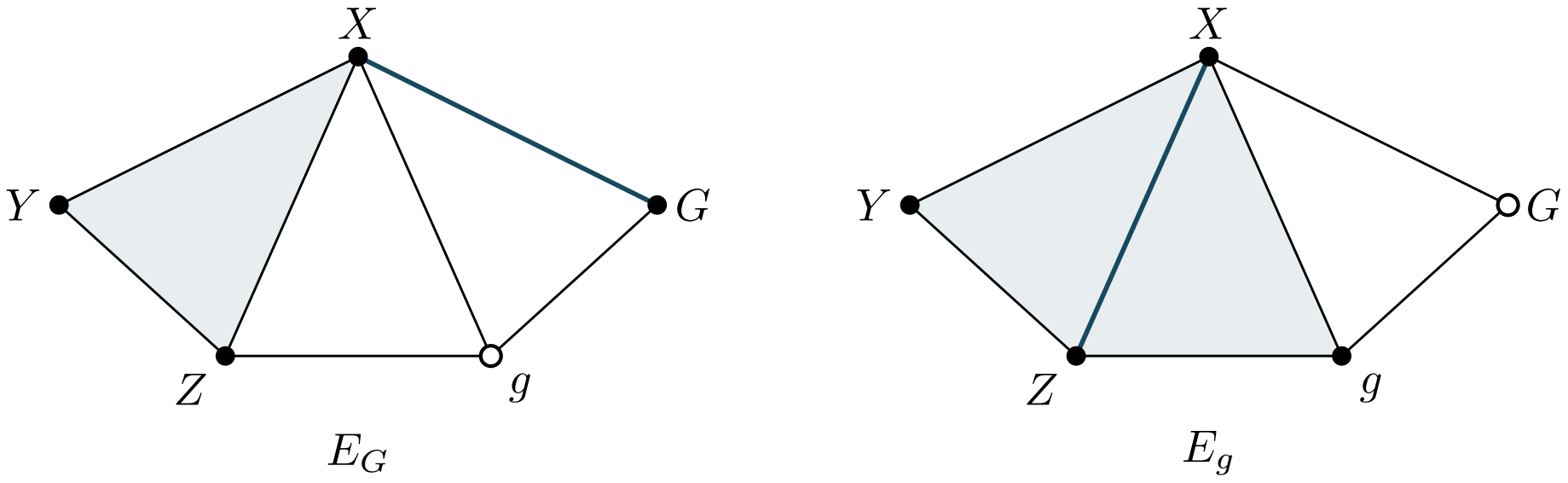
\begin{figure}[tbp]
\centering
\begin{tikzpicture}[x=1cm,y=1cm,line width=.55pt,
                    every node/.style={font=\small}]
\foreach \shift/\marked/\free/\subscript in {0/G/g/G,6.6/g/G/g}{
 \begin{scope}[xshift=\shift cm]
  \coordinate (X) at (0,1.35);
  \coordinate (Y) at (-2.32,.20);
  \coordinate (Z) at (-1.03,-.97);
  \coordinate (g) at (1.03,-.97);
  \coordinate (G) at (2.32,.20);
\fill[traceink!10] (X)--(Y)--(Z)--cycle;
  \ifdim\shift pt>0pt
   \fill[traceink!10] (X)--(Z)--(g)--cycle;
  \fi
  \draw (X)--(Y)--(Z)--(g)--(G)--cycle (Z)--(X)--(g);
  \ifdim\shift pt>0pt
   \draw[traceink,line width=1.06pt] (X)--(Z);
  \else
   \draw[traceink,line width=1.06pt] (X)--(G);
  \fi
  \foreach \p in {X,Y,Z,\marked} {\fill (\p) circle (2.15pt);}
  \draw[fill=white,line width=.8pt] (\free) circle (2.25pt);
  \node[above] at (X) {$X$};
  \node[left] at (Y) {$Y$};
  \node[below left] at (Z) {$Z$};
  \node[below right] at (g) {$g$};
  \node[right] at (G) {$G$};
  \node at (0,-1.72) {$E_{\subscript}$};
 \end{scope}
}
\end{tikzpicture}
\caption{Changing the marking in Case~2 of Lemma~\ref{triangle}.
Filled vertices are marked and shaded triangles have three marks.
On the left $XG$ is a bridge. On the right the two marked
triangles share $XZ$, the ends are $Y,g$ and $G$ is exterior.}
\label{fig:marks}
\end{figure}

For the derivative of the original objective, the two identities
$Y+g=2XZ$ and $Yg=X^2+Z^2$ give
\[
 (X+Z)^2=Yg+Y+g,\qquad (X+Z)'=\frac{2+Y+g}{2(X+Z)}.
\]
Since $|Y|,|g|\le1$, we have $\Re(Yg)\ge(9-7)/16$. Hence
$\Re((X+Z)^2)>0$. As $\Re(X+Z)>0$, both $X+Z$ and $2+Y+g$
have argument of absolute value less than $\pi/4$.
It follows that $H_P'=1+\Re((X+Z)')>1$.
\end{proof}

\subsection{Completion of the local argument}
\begin{proof}[Proof of Proposition~\ref{local}]
Take $R_0$ as in Lemma~\ref{triangle}. If $D(E)>0$, the tangent of
Proposition~\ref{tips} satisfies \eqref{target}. It remains to prove
loxodromicity on $U\setminus E$. Every weak $C\in U\setminus E$
is a contact adjacent to a mark by Lemma~\ref{growth}. Hence
$E\cup\{C\}$ is a marking with the same two ends. Applying the
nonparabolicity assertion of Proposition~\ref{tips} to each such
enlargement and using Lemma~\ref{floor} gives the claim. Throughout,
the tangent is the one obtained for $E$.

If $D(E)=0$, then $P=U=E$ and the labels of $E$ are loxodromic by
Lemma~\ref{floor}. For three labels apply Lemma~\ref{triangle}.
For two labels apply Lemma~\ref{aux} and use Lemma~\ref{growth} to
locate the contacts. Finally, if $E=\{A\}$ and there is a contact $X$,
then $X$ neighbours $A$. Lemma~\ref{aux} for $\{A,X\}$ opens $X$
and all other contacts in the $A$-fan, even if $X$ is parabolic.
In the absence of contacts, submersivity allows the prescription
$A'=v(A)$ from \eqref{vel}.
\end{proof}

\section{Trace bounds and marked fans}\label{fans}
\subsection{A uniform lower bound}
A label of least modulus can be compared with two kinds of nearby
labels. The first are its neighbours in the fan. The second are
the opposite vertices obtained by flipping the centre across two
consecutive neighbours. Together they give the following bound.

\begin{lemma}\label{floor}
On the closure $\bk\BQ$ every half-trace satisfies $|C|^2\ge2/3$. No half-trace lies in $(-1,1)$. Every weak label admits a positive lift.
\end{lemma}
\begin{proof}
If a map in $\BQ$ has a label of squared modulus at most $2/3$, choose such a label $C$ with minimal modulus. This is possible by \textup{(Q2)}. By signs and conjugation take $u=\alpha+i\beta$ with $\alpha>0$, $0\le\beta\le\pi/2$. Shifting and reversing the fan in \eqref{exp}, take $z=\tau+i\theta$ with $0\le\tau\le\alpha/2$ and $|\theta|\le\pi/2$. Put $H_j=\cosh(z+ju)$ and $D=\sinh u$. Since $F_j/C=\pm H_j/D$ with the same sign for all $j$, the
condition $|F_j|<|C|$ or $|2F_jF_{j+1}-C|<|C|$ is equivalent to
\[
 |H_j|<|D|\qquad\text{or}\qquad |2CH_jH_{j+1}-D^2|<|D|^2.
\]
The verification in \chk{01} covers $a=\sinh\alpha,c=\cos\beta$ in $[0,.82]$, $d=\sinh\tau$ in $[0,.41]$, and $\tan(\theta/2)$ in $[-1,1]$. It uses $3(a^2+c^2)\le2$, $4d^2(1+d^2)\le a^2$ and the addition laws through four steps on either side. Every box is excluded or has a strict witness. This contradicts minimality. Continuity gives the assertion on the closure.

At an elliptic limit one would have $\alpha\to0$, $\beta\to\theta\in(0,\pi/2]$. In the hyperbolic sine version of \eqref{exp} write the argument as $s+ju$. Arrange $|\Re s|\le\alpha/2$ and $0\le\Im s\le\pi$ by shifts and a common sign. Taking the nearest integer to $-\Im s/\beta$ gives a bounded $j$ and
$\limsup|F_j|\le\cot\theta\sin(\theta/2)\le1/2$.
The original shift can vary since the lower bound is uniform in the label.

For a nonparabolic weak value, set $r=|C|^2$ and $q=|C^2-1|$. Choosing the nearest real part in \eqref{exp} gives $2/3\le r(1+\cosh\alpha)/(2q)$. If $\Re C=0$, then $q=1+r$ and the right hand side is at most $(1+\sqrt2)/4$. A parabolic has lift $1$.
\end{proof}

\subsection{Runs in a fan}
The length of a run counts its labels. The span of a set of
indices is its diameter in $\Z$. The gap $m$ between two runs is
the difference of their closest indices. Write
\[
 r=|C|^2,\qquad q=|C^2-1|,\qquad d(C)=\min(|C-1|,|C+1|).
\]
For a nonparabolic weak centre with positive lift write
$C=\cosh u$ with $u=\alpha+i\beta$, $\alpha>0$, $|\beta|<\pi/2$.
As in \eqref{bar}, set
\[
 t=|u|,\qquad \zeta=i\pi/u,\qquad H=\Im\zeta=\pi\alpha/t^2.
\]
Call the centre \emph{short} if $t<1/2$ and \emph{moderate}
otherwise. In the sine form of \eqref{exp} consider the points
$w_{j,k}=j-p-k\zeta$, $j,k\in\Z$. A \emph{row} consists of the
points with a fixed $k$. For a short centre, each weak index $j$
will be assigned to the unique row for which $|w_{j,k}|<1.157$.

\begin{lemma}[Fan bounds]\label{fan}
If a marked centre has marked neighbours, they form one run of length at most five or two runs of length at most two each. A parabolic centre has at most two marked neighbours, consecutive if there are two. For a moderate centre $\alpha> 0.06$ and the span of \emph{all} weak indices is at most seven. For a short centre $H>1.213$ and each weak index $j$ admits a unique $k$ with $|w_{j,k}|<1.157$. There are at most two such rows, consecutive if there are two. Each row contains at most two weak positions, which are consecutive if both occur.

If there are two runs and at least one is a pair, the following are upper bounds.
\begin{center}
\begin{tabular}{@{}lrrrrrr@{}}
\toprule
$m$&2&3&4&5&6&$\ge7$\\
\midrule
$t$&0.970&0.850&0.710&0.600&0.515&0.500\\
$d(C)$&0.510&0.384&0.265&0.186&0.136&0.128\\
\bottomrule
\end{tabular}
\end{center}
Every gap at least seven requires a short centre, as does a gap of six between two pairs. If some weak neighbour is flanked by two positions of modulus at least one, then $\Re(C^2)\ge1/4$.
\end{lemma}
\begin{proof}
For $C=1$ the fan is $F_0\pm ij$. Two weak positions cannot be
more than two apart, and equality would force the middle value
to vanish. We may now take $C$ nonparabolic and $\beta\ge0$ by
conjugation. Write $w=w_{j,k}$. Since
$|\sinh(uw)|=|F_j\tanh u|$, Lemma~\ref{floor} gives the first
of the inequalities
\[
 \sinh(t|w|)\ge\sqrt{2/3}\,|\tanh u|,\qquad
 \min_{j,k}|w|\le\tfrac12\sqrt{1+H^2}.
\]
The second inequality follows by rounding the imaginary coordinate first. We use $|\sinh u|\ge\sin t$ for $t<\pi$. Indeed $\sin^2 t-\sin^2|\beta|\le t^2-\beta^2\le\sinh^2\alpha$. Also $|\tanh u|\le\tan t$ for $t<\pi/2$ by the power series. For all $0<t\le 0.64$ the preceding lower bound gives $|w|\ge f(t)/t$, where $f(t)=\arsinh(\sqrt{2/3}\sin t)$. Concavity and $f(0)=0$ give $f(t)/t\ge f(0.64)/0.64> 0.70$. If $t\ge 0.5$ and $\alpha\le 0.06$, then $\sin^2\beta\le1/3+\sinh^2(0.06)$, so $\beta< 0.63$ and $t< 0.64$. But $H\le 0.06\pi/0.25< 0.97$ would give $\min|w|\le\sqrt{1+0.97^2}/2< 0.70$, a contradiction.

If $t\le 0.5$ and $H\le 1.213$, then $\alpha\le 0.387t^2$ and $2\sinh^2\alpha\le 0.08t^2$. Since $q\ge t^2(1-t^2/3)$, we get $r=1+2\sinh^2\alpha-q\le1-0.8t^2$. Hence
\[
 |\tanh u|^2\ge\frac{t^2(1-t^2/3)}{1-0.8t^2}>
 \frac{t^2}{1-2t^2/9}\ge\tfrac32\sinh^2(\sqrt{2/3}\,t).
\]
The last step follows by bounding the series for $\sinh^2 x$ by $x^2/(1-x^2/3)$. Thus $|w|>\sqrt{2/3}$ and $H>\sqrt{5/3}$, again a contradiction.

For each weak position in a short fan we can choose $k$ so that
\[
  |w_{j,k}|\le\frac{\arcsin(\tan t)}{t}<1.157 .
\]
Indeed, the branches of the inverse hyperbolic sine differ by
signs and multiples of $i\pi$, and its principal series has
absolute majorant $\arcsin$. The ratio is bounded above by
$2\arcsin(\tan 0.5)$ by positivity of the coefficients. The
Taylor bounds $\tan 0.5< 0.54631<\sin 0.5785$ suffice. The choice of
$k$ is unique since $|\zeta|>2\pi$.

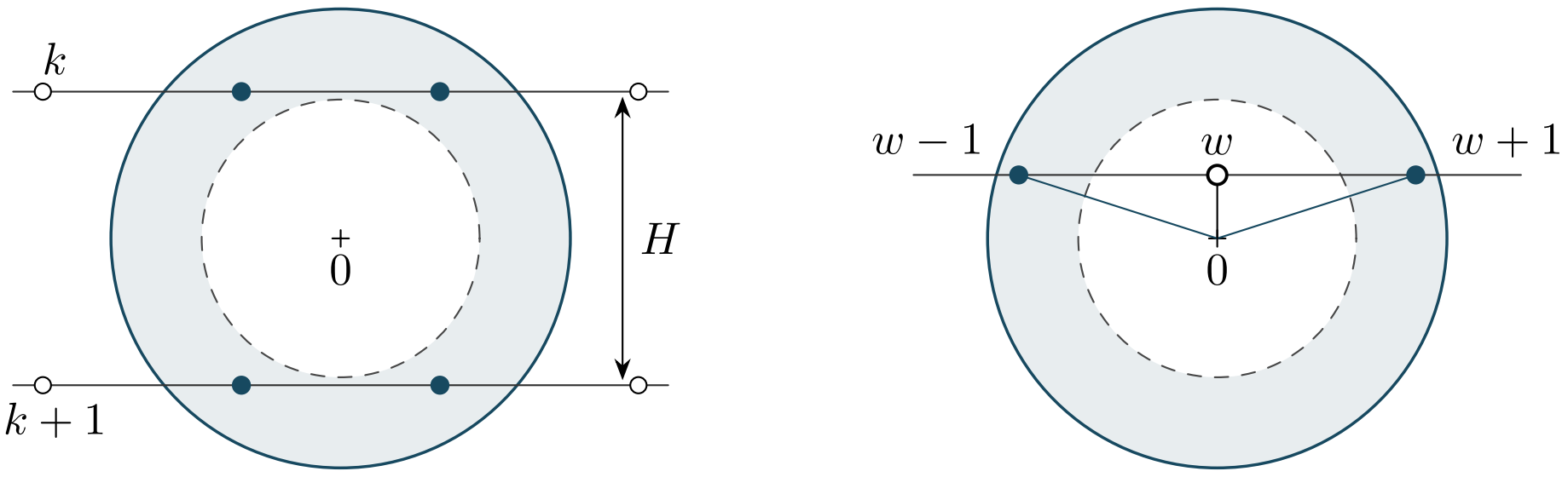
\begin{figure}[tbp]
\centering
\begin{tikzpicture}[x=1.54cm,y=1.54cm,font=\small,line cap=round]
  \foreach \dx in {-34mm,34mm}{
    \begin{scope}[xshift=\dx]
     \path[fill=traceink!10,even odd rule] (0,0) circle[radius=1.157] (0,0) circle[radius=0.70];
     \draw[traceink,line width=0.65pt] (0,0) circle[radius=1.157];
     \draw[black!72,thin,dashed] (0,0) circle[radius=0.70];
     \draw[thin] (-0.042,0)--(0.042,0) (0,-0.042)--(0,0.042);
     \node[below] at (0,0) {$0$};
    \end{scope}
  }
  \begin{scope}[xshift=-34mm]
    \foreach \yy in {-.74,.74}{
      \draw[black!80,thin] (-1.65,\yy)--(1.65,\yy);
      \foreach \xx in {-.5,.5} \fill[traceink] (\xx,\yy) circle[radius=2.1pt];
      \foreach \xx in {-1.5,1.5} \draw[thin,fill=white] (\xx,\yy) circle[radius=1.8pt];
    }
    \node[above] at (-1.44,.74) {$k$};
    \node[below] at (-1.44,-.74) {$k+1$};
    \draw[<->,>=Stealth,thin] (1.42,.715)--(1.42,-.715) node[midway,right] {$H$};
  \end{scope}
  \begin{scope}[xshift=34mm]
    \draw[black!80,thin] (-1.53,.32)--(1.53,.32);
    \draw[traceink,thin] (-1,.32)--(0,0)--(1,.32);
    \draw[thin] (0,0)--(0,.32);
    \foreach \xx in {-1,1} \fill[traceink] (\xx,.32) circle[radius=2.1pt];
    \draw[fill=white,line width=.72pt] (0,.32) circle[radius=2.1pt];
    \node[above left,xshift=-4pt] at (-1,.32) {$w-1$};
    \node[above right,xshift=4pt] at (1,.32) {$w+1$};
    \node[above=0.7pt] at (0,.32) {$w$};
  \end{scope}
\end{tikzpicture}
\caption{The annulus $0.70<|w|<1.157$ in a short fan.
Left, at most two horizontal rows can meet the annulus, since their
spacing is $H>1.213$. Right, if two points of a row two units apart
were weak, their midpoint would lie in the forbidden inner disk.
The lattice translates are schematic.}
\label{fig:rows}
\end{figure}

All chosen points therefore lie in the annulus in
Figure~\ref{fig:rows}. Since $H>1.213$, at most two consecutive
rows meet this annulus. Within a row the spacing is one, so the
span is at most two. If both $w-1$ and $w+1$ were chosen, then
\[
 |w|^2=\tfrac12\bigl(|w-1|^2+|w+1|^2\bigr)-1<1.157^2-1<0.59^2,
\]
contrary to the lower bound $|w|>.70$ for \emph{every} lattice
point. Thus each row contains at most two weak positions and they
are consecutive. Indices $j$ in different rows differ by at least
$\pi/t-2(1.157)>3$. The sector assertion in this range follows
from $q\le\sinh^2(0.5)$.

For $t\ge 0.5$, normalize the sine form to
\[
|F_j|^2=\frac rq\{\sinh^2((j+h)\alpha)+\sin^2(\theta+j\beta)\},
\quad 0\le h\le1/2,\quad |\theta|\le\pi/2 .
\]
Since $\alpha> 0.06$ and $q/r\le5/2$, $|j|>30$ is impossible for a weak index. Computation \chk{02} uses the box
$[0.049,0.882]\times[0,1.571]\times[0,1/2]\times[-1.571,1.571]$
in $(\alpha,\beta,h,\theta)$. Positions with $|(j+h)\alpha|>2$
can be omitted since $\sinh^2 2>5/2$. For the remaining indices
in $[-30,30]$ let $I_-$ consist of those for which the upper
bound on $|F_j|^2$ is less than one, and $I_+$ of those for which
the lower bound is at most one. The check bounds the span of
$I_+$ and tests the run and gap estimates for every choice
$I_-\subseteq I\subseteq I_+$. This covers every marking, since
strictly small positions are compulsory. It also checks
$\Re(C^2)=r-2\sinh^2\alpha\sin^2\beta\ge1/4$ whenever an index
of $I_+$ has neither neighbour in $I_-$. Finally,
$d(C)\le\cosh t-1$ gives the second row of the table.
\end{proof}

We record two consequences used in the computations. With $s=\sinh^2\alpha=(r+q-1)/2$, weak positions $k$ apart imply
\begin{equation}\label{span}
 \cosh(k\alpha)\le 1+2q/r,\qquad s\ge 0.049^2\quad\text{or}\quad s\ge 0.08q^2.
\end{equation}
The first inequality follows by taking the larger absolute real part in \eqref{exp}. For a moderate centre we have $s>0.06^2$. For a short centre, $\alpha>1.213t^2/\pi$ and hence $s\ge 0.08q^2$ by Lemma~\ref{fan} and $q\le\sinh^2t\le 1.09t^2$ in the short range. Both inequalities hold at a parabolic with $\alpha=0$. Lower bounds on the left in \eqref{span} can use $\alpha\ge\sqrt{s}(1-s/6)$ for $0\le s\le1$ and the positive terms through degree six of $\cosh$.

\section{Transversals in the Farey tree}\label{geom}
The following order constraint at two joints determines how consecutive blocks of marked triangles meet.

\begin{lemma}[Order]\label{order}
If $X,Y$ are joints of a marked triangle $XYZ$, the other run at each joint lies on the side of $Z$. Thus in the $X$-fan numbered $F_{-1}=Y,F_0=Z$ all other marks have positive index, and similarly at $Y$.
\end{lemma}
\begin{proof}
Both displayed runs already have length two. All three flips of the triangle are therefore unmarked. Computation \chk{03} uses positive lifts of $X,Y$ and conjugates to $\Im X\ge0$. The four real coordinates lie in $[0,1]^3\times[-1,1]$. Both values
\[
 Z=XY\pm i\sqrt{1-(X^2-1)(Y^2-1)}
\]
are tested. Necessary conditions are the floor of Lemma~\ref{floor} on the three fans through six steps in each direction, \eqref{span} including span three at the joints, and the exterior inequalities for the flips used in the check. For a proposed side, walk from the nearer end of the pair. Up to the next run the intervening positions have modulus at least one. A gap $m=2,\ldots,6$ needs a weak position and span $m+1$. Larger gaps require the first six positions exterior, span at least eight and $d\le.128$. The computation tests $2XY-Z$ and $2YZ-X$ directly. Omitting an exterior inequality can only enlarge the set still to be excluded. The check excludes either wrong side together with either continuation at the other joint. In the program $\textnormal{arms}(x,z,y)$ tests continuation towards $y$.
\end{proof}

\penalty-300\relax
\begin{lemma}[Transversal]\label{trans}
Let $E$ be a marking with $D=D(E)>0$. There is a segment
$T=(\Delta_0,\ldots,\Delta_D)$ of length $D$ meeting every $L_V$
with $V\in E$. The unique labels $A\in\Delta_0\setminus\Delta_1$
and $B\in\Delta_D\setminus\Delta_{D-1}$ are marked, and $T$ is
the shortest path between $L_A$ and $L_B$.
\end{lemma}
\begin{proof}
In the induced Farey graph of $E$, each simple cycle bounds an ideal polygon triangulated by diagonals between its vertices. Thus the blocks are the bridges and the maximal edge-connected clusters of marked triangles. Distinct blocks share at most one vertex. At a vertex, consecutive marked neighbours span triangles, and the triangles of any one polygon there are consecutive. Thus the runs correspond to incident blocks and the joints are precisely the cut vertices.

No marked triangle has three marked flips. Indeed,
\[
 \frac{|x^*|^2-|x|^2}{4|yz|^2}=1-\Re\frac{x}{yz}.
\]
The cyclic sum is one by \eqref{eq}, whereas each term is at most
$3/16$ if its flip is weak, by Lemma~\ref{floor}. Hence the
triangles of each polygonal block form a path in the dual tree.
A polygon with at least two triangles has just two ears, and only
ears can be joints by Lemma~\ref{fan}. A single triangle has at
most two joints by Lemma~\ref{order}, since three would impose
opposite orders at one vertex. Thus the tree of blocks and cut
vertices is itself a path.

Traverse the blocks in this order, following the dual path in
each polygon. At a joint $X$ number the closest neighbours in the
two runs $F_0,F_m$. Between the runs insert the chain
\[
 (X,F_j,F_{j+1}),\qquad 0\le j<m.
\]
Consecutive triangles share $XF_{j+1}$, so this portion of $L_X$
has length $m-1$. If a run is a pair, attach the chain across the edge it shares
with the marked triangle. For instance, the inserted triangles in
Figure~\ref{fig:path} are $\Delta_1,\Delta_2,\Delta_3$.
At an internal bridge $XY$ the two chains end at triangles
incident to $XY$. If these coincide, retain just one copy.
Otherwise join them by the dual edge across $XY$. At a terminal
bridge start or stop at the inward transition triangle.

There is no reversal. At an intermediate one-face block the two edges are $XZ,YZ$ by Lemma~\ref{order}. At a polygonal ear the transition edge contains the ear and the next edge in the polygon does not. At a common transition triangle on a bridge the two edges are again distinct. This gives a geodesic meeting all lines. At a terminal bridge take its free vertex, at a terminal single face the ear farther from the next run, and at a larger terminal polygon the unused ear. For one polygon alone take its two ears. These labels drop out on the first inward step. Convexity of lines in a tree shows that the segment realizes their distance. Its length is therefore exactly $D(E)$.
\end{proof}

Write $U=U(T)$ for the $D+3$ labels on $T$. A subset missing $A$ or $B$ has diameter at most $D-1$, by deleting the corresponding end triangle. Any marking between $\{A,B\}$ and $U$ has the same transversal, since its transversal must contain the shortest path between the two end lines.

\begin{lemma}[Exterior contacts]\label{outside}
For a marking as in Lemma~\ref{trans}, every weak label outside $U$ neighbouring a mark is adjacent to $A$ or $B$.
\end{lemma}
\begin{proof}
Adjoin the label $C$ to $E$. The new transversal contains $T$ and
meets $L_C$ on an extension of $T$. By symmetry suppose this
extension leaves $\Delta_0=AXY$ across $AX$, where $XY$ is the
inward edge. Any old marked line meeting $L_C$ must traverse the
edge dual to $AX$, since it meets $T$ as well. If $C$ is not
adjacent to $A$, it must therefore be adjacent to $X\in E$.

In the $X$-fan number $A,Y$ by $0,1$. Then $C$ has index at most
$-2$. For any old marked neighbour of $X$, its line, $L_X$ and $T$
intersect pairwise and hence share a vertex. Thus every such
neighbour other than $A$ has positive index. The same argument at
$A$ shows that its only possible old marked neighbours are $X,Y$.

If $Y$ is unmarked, a path to $B$ requires a marked index at least
two, giving three runs at $X$. If $Y$ is marked, the pair $A,Y$
and the separate $C$ leave no room for another marked neighbour
of $X$. The path must continue through $Y$. In its fan with $A,X$
at $0,1$, the next marked index is at least three, since index two
would neighbour $X$. The separated runs at $X,Y$ point towards
$A,X$, respectively, contradicting Lemma~\ref{order}.
\end{proof}

\section{A maximum principle for trace differentials}\label{speed}
We now prove the estimates that prevent a positive maximum of
the speeds from occurring only in the interior of $T$. We treat
in turn a shared edge, a joint and a single triangle between
two joints. At a joint $X$ use the positive lift. The input of a
singleton run is its value. For a pair $V,W$ use $(V+W)/2$ with
the signs prescribed by the $X$-recursion. The simultaneous sign
change preserves the speed of the mean, whereas changing just
one sign can alter it.

\subsection{Two adjacent triangles}
\begin{lemma}\label{rhombus}
Let $a,v,u$ and $b,v,u$ be marked triangles across $vu$. For any tangent, if $L=\max(|a'|,|b'|)>0$, then $\max(|v'|,|u'|)<L$. If $L=0$ both derivatives vanish.
\end{lemma}
\begin{proof}
Put $A=|v|^2$, $B=|u|^2$, $C=|a|^2$, $D=|b|^2$ and $P=v^2/A$, $Q=u^2/B$, $R=BP+AQ$. Since $a+b=2vu$ and $ab=v^2+u^2$,
\[
 H=|v^2-u^2|^2=2(A^2+B^2)-CD\ge7/9,\qquad |R|^2=CD .
\]
Taking absolute squares in $(a-vu)^2=v^2u^2-v^2-u^2$ gives
$\Re R=(C+D)/2-(C-D)^2/(8AB)$.
Hence $|1-R|^2=(1-C)(1-D)+(C-D)^2/(4AB)\le(2-C-D)^2/(4AB)$.
Using $\Re P\ge\Re(P\bar R)-|1-R|$ yields
\[
 4B\Re(v^2)\ge2A(B^2+CD-A^2)-(A+B)(2-C-D).
\]
Set $N=|vb-u|^2+|va-u|^2=A(C+D)+2B-4B\Re(v^2)$. Substitution gives
\[
 2H-N\ge -2A(1-A)^2-4B(1-B)+2AB^2+B(C+D)-2(1-A)CD\ge4/27 .
\]
The first three terms and the sum of the last two are separately nondecreasing on $[2/3,1]^4$. Evaluate at the lower corner. Differentiating the two identities for $a+b$ and $ab$ gives
$2(v^2-u^2)v'=(vb-u)a'+(va-u)b'$.
Cauchy's inequality gives $|v'|^2\le NL^2/(2H)$, and interchanging $v,u$ finishes the proof.
\end{proof}

\subsection{Two runs at a joint}
\begin{lemma}\label{joint}
The two inputs at a joint are local holomorphic coordinates. If $L$ is the maximum of the moduli of their velocities, then $|X'|\le 0.6L$. One can use $0.5L$ for two singletons at gap three, $0.4L$ for two pairs, and $0.30L$ for two singletons at gap at least seven or for a gap at least six involving a pair.
\end{lemma}
\begin{proof}
Write $T_j,U_j$ for the Chebyshev polynomials of the first and second kinds. We detail the finite tests, then treat all remaining gaps.

\smallskip\noindent
\emph{An isolated input.}
For two singletons at gap two put $a=F_0$, $G=F_1$, $b=F_2$. Here $1\le |G|\le\sqrt{3/2}$ by $a+b=2XG$. Maximality of the two singleton runs gives $|F_{-1}|=|2Xa-G|\ge1$ and $|F_3|=|2Xb-G|\ge1$. Use the differentiated identity of Lemma~\ref{rhombus} with $v=X,u=G$. Computation \chk{04} uses $X$ in the first quadrant of the unit square, $\Re G\in[0,5/4]$, $|\Im G|\le5/4$, and both roots for $a,b$. It verifies
$5(|Xb-G|+|Xa-G|)<6|X^2-G^2|$.
This gives $|X'|\le 0.6\max(|a'|,|b'|)$. To see regularity even if $a=b$, solve $(2XG,X^2+G^2)=(a+b,ab)$ for $(X,G)$. The Jacobian determinant on the left is $4(G^2-X^2)\ne0$ by the strict inequality. Thus $a,b$ are coordinates.

Otherwise start at the isolated input $M=F_0$ and write
\begin{equation}\label{cheb}
 e^2=(X^2-1)(M^2-1)-1,\qquad F_j=T_j(X)M+U_{j-1}(X)e\quad(j\ge1).
\end{equation}
The far input $J$ is $F_m$ for a singleton and $(F_m+F_{m+1})/2$ for a pair. Computation \chk{05} tests $3\le m\le6$ and $2\le m\le5$, respectively. By signs and conjugation the box for $X,M$ is $[0,1]^3\times[-1,1]$. For both roots impose the marked bounds, exterior inequalities in the gap, and the first exterior position beyond each run. The test gives $1000|e|\ge1$ and $3|J_X|>5(1+|J_M|)$, using $|J_X|>2(1+|J_M|)$ instead for two singletons at gap three. Thus $(X,M)$ and then $(M,J)$ are coordinates, and the bounds follow by solving $J'=J_M M'+J_X X'$.

\smallskip\noindent
\textit{Two pairs.}
Write $F_0=M-N,F_1=M+N$ and $k=m+1$. The next pair is $P-R,P+R$, where
\begin{align}
 N^2&=\frac{(X-1)M^2-X^2/2}{X+1},\label{N}\\
 P&=T_k(X)M+(X+1)U_{k-1}(X)N,\qquad
 R=T_k(X)N+(X-1)U_{k-1}(X)M. \label{pair}
\end{align}
These identities follow by applying the fan recursion to the mean and half-difference. The span is at least four. By \eqref{span}, $1+8s(1+s)\le2+6s$, so $s\le1/4$. Hence $(\Im X)^2=s(1+s-r)\le7/48$ and $(\Re X)^2\ge25/48$. Choose the sign of $M$ by changing the common sign of the $X$-fan. The pairs occupy $0,1$ and $m+1,m+2$. Maximality and the gap give exterior positions $-1$, $2,\ldots,m$ and $m+3$. Computation \chk{06} uses $[11/16,1]\times[0,13/32]$ for $X$ and $[0,1]\times[-1,1]$ for $M$. For $2\le m\le5$ and either sign of $N$, it gives $N\ne0$ and $2|P_X|>5(1+|P_M|)$, which suffice as before.

\smallskip\noindent
\textit{All other gaps.}
The distance $h$ between the midpoints of the two runs is $m,m+1/2,m+1$, respectively, for two singletons, a mixed pair of runs, or two pairs. Thus $h\ge6.5$ and $|X-1|\le 0.136$ by Lemma~\ref{fan}. With $X=\cosh u$, define
$f_0=\tanh u$ for a singleton and $f_1=2\sinh(u/2)/X$ for a pair. The inputs $I,J$ obey
$f_i I=\cosh z$, $f_j J=\cosh(z+hu)$
by \eqref{exp}. Both factors have modulus at most $0.604$ and their $u$-derivatives have modulus at most $1.522$. Indeed $|X|\ge 0.864$, $|\sinh u|^2\le 0.272$ and $4|\sinh(u/2)|^2=2|X-1|\le 0.272$. The derivatives are $X^{-2}$ and $(2-X)\cosh(u/2)/X^2$, with $|\cosh(u/2)|^2=|1+X|/2\le1$. Since $|I|,|J|\le1$, the moduli of $\sinh z$ and $\sinh(z+hu)$ are at least $\sqrt{1-0.604^2}> 0.796$. 
Dividing the differentiated equations by the respective hyperbolic
sines expresses $z'$ and $z'+hu'$ in terms of the two inputs.
Subtracting and putting $L=\max(|I'|,|J'|)$ gives
\[
 0.796h|u'|\le 2\cdot 0.604L+2\cdot 1.522|u'|.
\]
Since $h\ge6.5$, the coefficient $0.796h-2\cdot 1.522$ is positive.
For $L>0$ we obtain
\[
 |X'|=|\sinh(u)u'|
 \le\frac{\sqrt{0.272}\,(2\cdot 0.604)}{0.796h-2\cdot 1.522}\,L
 < 0.296L< 0.30L .
\]
If $L=0$, both $u'$ and $z'$ vanish. The fan formula then fixes
every entry to first order, so the tangent is zero.
\end{proof}

\subsection{Endpoint coordinates}
In an interior single triangle $XYZ$ with joints $X,Y$ take both positive. Let $e=Z-XY$, $p=YZ-X$, $r=XZ-Y$. Computation \chk{07} gives
\[
 d(Z)>10^{-6},\qquad 5(|p|+|e+r|)<13|e|,\qquad
 5(|r|+|e+p|)<13|e|.
\]
It uses the box and roots of Lemma~\ref{order}, all three exterior flips and span at least three at both joints. If span seven is impossible at a joint, some position two to five steps beyond an end of its pair must be weak. The check tries both sides. Since $eZ'=pX'+rY'$, the velocities of the two inputs $(Y+Z)/2,(X+Z)/2$ have modulus at most $1.3\max(|X'|,|Y'|)$.

At a terminal bridge or an end of a polygon with at least two faces, use the end label $A$ itself as endpoint function. At a terminal single face $AXY$ with joint $X$ and far ear $A$, use $M=(A+Y)/2$ in the positive $X$-fan. Use the same rule at the other end.

\begin{proposition}[Endpoint coordinates]\label{coordinates}
The endpoint functions are local holomorphic coordinates. If the larger endpoint speed is $V$, all joint speeds are at most $.6V$, and all individual speeds in polygons of at least two faces are at most $V$.
\end{proposition}
\begin{proof}
Let $K$ be the maximum of the speeds of the endpoint functions,
the joints and their run inputs, and the vertices of all bridges
and all polygons with at least two faces. A terminal single face
thus contributes its joint and the mean of the other two labels.
The separate velocities of these two free vertices are not needed.

Suppose $K>0$. Each joint has speed at most $0.6K$ by
Lemma~\ref{joint}. In a polygon with at least two faces, each
non-ear lies on a shared edge. Its speed is strictly less than $K$
by Lemma~\ref{rhombus}, also when both opposite speeds vanish.
Every ear of such a polygon and every bridge vertex is either a
joint or an endpoint.

It remains to check the inputs. A pair in a larger polygon averages
the two labels on the shared edge opposite the joint, so its speed
is less than $K$. An input from an interior single face has speed
at most $1.3(0.6)K= 0.78K$ by \chk{07}. A singleton input is a bridge
vertex. The only remaining inputs are the endpoint means. Thus a
positive maximum must be an endpoint speed, and $K=V$.

If both endpoint differentials vanish on a tangent, we now have $K=0$. If there is a joint, both its inputs are fixed to first order, so Lemma~\ref{joint} gives a zero tangent. Otherwise positive diameter requires a polygon with at least two faces. All three entries of a face are then fixed to first order, again giving a zero tangent. The endpoint differential is injective and the surface has complex dimension two. This proves the coordinate assertion and the speed bounds.
\end{proof}

\section{Deformations at the endpoints}\label{ends}
Proposition~\ref{coordinates} allows us to prescribe the velocity
at each end independently. We may choose the signs of the two
endpoint functions separately, even if the resulting signs do not
come from a single global lift. Within each fan the signs still
follow its recursion. For a terminal single face choose $\Re M>0$
as justified in Section~\ref{face} and set $M'=1$. For an end
label $A$ used directly as a coordinate take its positive lift and
prescribe
\begin{equation}\label{move}
 A'=1\quad(t\ge1/2),\qquad
 \zeta'=16i,\quad A'=-16u^2\sinh u/\pi\quad(t<1/2).
\end{equation}
These speeds have modulus at most one, and the short speed has modulus less than $.664$. Both increase $\Re A$. Indeed after conjugation $\pi/4<\arg u\le\arg\sinh u<\pi/2$. The inequality $\arg u\le\arg\sinh u$ follows from $\tan\beta/\tanh\alpha\ge\beta/\alpha$. If $b(A)\ge4\pi$ then $t<1/2$ and $b'=-16$.

\subsection{Short fans}\label{wind}
For $0<t=|u|<1/2$ write \eqref{exp} as $F_j=i\coth u\sinh((j-p)u)$.
The signs of values in the following coordinate can be chosen locally
and held fixed under differentiation. Put
\[
 f(u,g)=\frac{\arcsin(g\tanh u)}{u},\qquad
 B(t)=\frac{\arcsin(\tan t)}t.
\]
For $|g|\le1$ the power series for $\arcsin$ and the absolute majorant
$\tan t$ for $\tanh u$ give
\begin{equation}\label{bounds}
 |f-g|< 0.157,\qquad |f_g-1|< 0.305,\qquad
 \frac{t^2}{\pi}|f_u|< 0.063.
\end{equation}
Indeed the three majorants are
$B(t)-1$, $\tan t/(t\sqrt{1-\tan^2 t})-1$ and $t^2 B'(t)/\pi$.
Their series have nonnegative coefficients. At $t=1/2$ use
$\tan(0.5)< 0.54631$, $0.5779<\arcsin(\tan(0.5))< 0.5785$ and
$\pi>3.1415$ in the displayed formulas, with
$t^2 B'(t)=t\sec^2 t/\sqrt{1-\tan^2 t}-\arcsin(\tan t)$.
These bounds follow from the alternating sine and cosine series through
degrees nine and ten, bounding the remainders by the next term.

A weak position $j$ has an integer $k$ and a sign $g=\pm F_j$ such that
\[
 f(u,g)=i(j-p-k\zeta),\qquad |j-p-k\zeta|<1.157 .
\]
This follows by solving the sine equation. The integer $k$ is unique
because $|\zeta|>2\pi$. It specifies the row. At a fixed position the
identity continues locally with those signs and indices, since
$|g\tanh u|<1$.

For the next lemma a dot denotes differentiation with the velocity
normalized by $\dot\zeta=i$. Under the short prescription in
\eqref{move}, this means $\dot X=X'/16$. In particular,
$|X'|\le1$ implies $|\dot X|\le1/16< 0.114$.

\begin{lemma}[Different rows]\label{rows}
Let $H=\Im\zeta>1.213$. Suppose that $X$ is a weak neighbour and $G$
is a neighbour of modulus one on another row. Suppose also that the
positions immediately flanking $G$ in this fan have modulus at least one.
If $\dot\zeta=i$ and $|\dot X|\le 0.114$, then
$\Re(\overline G\dot G)>0$.
\end{lemma}
\begin{proof}
The two rows are consecutive since $2H>2(1.157)$. Negating both
signed values if necessary gives for some integer $n$
\[
 f(u,G)-f(u,X)=i(n-\zeta),\qquad
 \Re f(u,G)\ge H-1.157> 0.056.
\]
We first show $|\Im G|< 0.70$. Conjugate just for this estimate to write
$y=\Im G\ge0$. Put $A=\cosh u$ and
$D=\sqrt{1+(1-G^2)\sinh^2u}$ with $\Re D>0$.
The flanking entries are $AG\pm iD$, up to sign.
Here $|A-1|< 0.128$ and $|D-1|\le1-\sqrt{1-2\sinh^2(0.5)}< 0.326$.
Since $1-G^2=-2iyG$,
\[
 AG-iD=G-i+(A-1)G\left(1-2y\frac{A+1}{D+1}\right).
\]
If $y\ge 0.70$, its modulus is at most
$\sqrt{0.60}+ 0.128(1+2(0.128+0.326)/(2- 0.326))<1$,
a contradiction. Hence $|\Re G|>\sqrt{0.51}$, and \eqref{bounds}
and $\Re f(u,G)> 0.056$ select the positive sign.

Differentiate the row identity, using $\dot u=-u^2/\pi$. It gives
\[
 f_g(u,G)\dot G=1+E,\qquad
 |E|\le 1.305\cdot 0.114+2(0.063)< 0.275 .
\]
Multiplying by $\overline{G f_g(u,G)}$ and taking real parts yields
\[
 |f_g(u,G)|^2\Re(\overline G\dot G)
>\sqrt{0.51}-0.305-1.305\cdot 0.275>0.\qedhere
\]
\end{proof}

\begin{lemma}[A triangle near a parabolic]\label{cusp}
For a marking consisting of a nonparabolic triangle, if one positive
lift $X$ is sufficiently close to $1$, there is a tangent opening all
contacts, increasing $H_P$ and decreasing $b(X)$. The other two
barriers are bounded there by a uniform constant.
\end{lemma}
\begin{proof}
Consider a marked triangle $X,Y,Z$ with $X$ sufficiently close to $1$.
Write $Y=M-N$, $Z=M+N$ in the positive $X$-fan, with $\Re M\ge0$.
We have
\[
 N^2=\frac{(X-1)M^2-X^2/2}{X+1}.
\]
At any limit as $X\to1$, $N=\pm i/2$.  Put $p=|M|^2$,
$q=|\Im M|$.  Lemma~\ref{floor} and the marked bounds give
$5/12+q\le p\le3/4-q$, in particular $q\le1/6$.
The exterior flip $g=2YZ-X$ satisfies at the limit
\[
 1\le |g|^2=4(p-1/4)^2+4q^2\le(1-2q)^2+4q^2\le1 .
\]
Thus $M=\sqrt3/2$, $g=1$ and $\{Y,Z\}=\{e^{i\pi/6},e^{-i\pi/6}\}$.
The $Y$-fan has consecutive entries $1,Z,1$ at the limit.  Both next
entries are $2Y-Z$, of modulus $\sqrt3$, and all subsequent entries
grow strictly by the recursion.  The same holds at $Z$.  Local uniform
divergence of these two fans leaves $g$ as their only possible exterior
contact near the limit.

Now prescribe $M'=1$, $X'=v(X)$ for $X\ne1$.  These are coordinates
since $N\ne0$.  We have $X'\to0$, $Y',Z'\to1$ and $g'\to4M$.
Consequently both ears increase in modulus and real part, and $g$
opens if it is a contact.  The pair $Y,Z$ fills a row at $X$.
All contacts on the other row open by the estimate of Lemma~\ref{rows} with time rescaled by $16$,
since $|Y'|/16< 0.114$ sufficiently close to the limit.
The adjacent positions flanking any such contact lie outside the
marked pair by the row separation in Lemma~\ref{fan}. We have $b'(X)=-16$,
and the other two marks stay away from the parabolics. The estimates
are uniform since any sequence tending to this boundary admits a
subsequence with the limiting data just found.
\end{proof}

\subsection{A common test for moderate contacts}\label{contact}
Number the $A$-fan with $G_0=g$, $|g|=1$, and $G_n=X$ a specified mark. Take $\Im A\ge0$ by conjugation and choose the common fan sign so $g=(1+is)/(1-is)$, $-1\le s\le1$. Write
\[
 e^2=(A^2-1)(g^2-1)-1,\qquad G_j=T_j(A)g+U_{j-1}(A)e .
\]
Test both roots. For any polynomial quantity $W$ built by flips, propagate two columns $W_1,W_2$ by the product rule so that
\begin{equation}\label{columns}
 eW'=W_1 A'+W_2g',\qquad ee'=A(g^2-1)A'+g(A^2-1)g'.
\end{equation}
For instance the columns for $G_n$ are
$e(T_n'g+U_{n-1}'e)+U_{n-1}A(g^2-1)$ and
$eT_n+U_{n-1}g(A^2-1)$. Suppose $A'=1$ and $|W'|\le v$.
Multiplying the first identity in \eqref{columns} by
$\bk{gW_2}$ and taking real parts gives
\[
 |W_2|^2\Re(\bar g g')
 \ge -\Re(\bk{gW_2}W_1)-v|e|\,|W_2|.
\]
Thus the sufficient test for opening the contact is
\begin{equation}\label{opentest}
 -\Re(\bk{gW_2}W_1)>v|e|\,|W_2|.
\end{equation}
This forces $W_2\ne0$ and involves no division by $e$, so it
applies even when $e=0$. More importantly, it holds uniformly for
the entire disk $|W'|\le v$. We may therefore use the same
endpoint prescription for every contact, independently of the
choice made at the opposite end within this bound.

The moderate range requires $|A-1|\ge1-\cos(0.5)> 0.1224$ and $|A|^2+|A^2-1|=1+2\sinh^2\alpha>1.0048$. 
The first inequality uses $|\sinh(u/2)|\ge\sin(t/2)$. The short range requires $|A-1|< 0.128$. The overlap is intentional.

\subsection{Ends of larger polygons}
Let the first two faces be $AXY,XYZ$. The only marked neighbours
of $A$ are $X,Y$. If $A$ is short, the pair fills one row.
Every contact in this fan is therefore on the other row, with
both flanking positions exterior by Lemma~\ref{fan}. Since
$|X'|\le1$ by Proposition~\ref{coordinates}, Lemma~\ref{rows}
opens all these contacts.

For moderate $A$, computation \chk{09} gives $\Re A\ge 0.75$,
$\Re(A^2)\ge1/4$ and $\Re Z>0$ with the sign compatible with $A$.
The box for $A$ is $[0,1]^2$ and that for $Z$ is $[-1,1]^2$.
We use $|A+Z|=2|XY|\ge4/3$ and
\[
 X,Y=\tfrac12\big(\sqrt{AZ+A+Z}\ \pm\sqrt{AZ-A-Z}\big).
\]
Changing the roots only interchanges or simultaneously negates $X,Y$. The two positions just outside the pair in the $A$-fan are exterior. The computation of the sector bounds uses the entire stated box without imposing a moderate lower cutoff.

Computation \chk{10} uses $(\Re A,\Im A,s)\in[0.75,1]\times[0,1]\times[-1,1]$ in Section~\ref{contact}. With the order chosen from the contact towards the pair, $X,Y$ occupy $n,n+1$. Testing $1\le n\le8$ suffices by Lemma~\ref{fan}. Use $Z=2XY-A$ as $W$ in \eqref{opentest} with $v=1$. The first three steps in the $X$- and $Y$-fans from $A$ away from the polygon are exterior. An immediate mark would destroy the ear and a later one would give a run of length at least three and another run. This justifies those additional exclusions.

\subsection{Terminal bridges}\label{bridge}
Let $X$ be the sole marked neighbour of $A$. In the $X$-fan start at $F_0=A$, with the other run starting at $F_m$. Its input $J$ has $|J'|\le1$. By the isolated-neighbour bound of Lemma~\ref{fan} both $A,X$ satisfy $\Re(C^2)\ge 1/4$. Indeed a marked bridge edge is in no marked triangle. Thus $|\Re C|\ge\sqrt{11/24}> 0.677$, $|\Im C|\le\sqrt{3/8}< 0.613$. If the other run is a singleton the same applies to that neighbour.

For the moderate case use $1\le n\le7$ in Section~\ref{contact}. For a short centre, different rows are covered by Section~\ref{wind}, and the same row needs only $n=1$. Computation \chk{11} takes the box $[5/8,1]\times[0,5/8]\times[-1,1]$. In the moderate case first test \eqref{opentest} for $W=X$ with the bound $0.6$, improved to $0.5$ for two singletons at gap three. For $m\ge7$ both run types use $0.30$, $d(X)\le 0.128$, span at least seven and six exterior positions.

For $2\le m\le6$ reconstruct the remote run by taking either $G_{n-1}$ or $G_{n+1}$ as $F_1$ and iterating $F_{j+1}=2XF_j-F_{j-1}$. One branch is exempt when $m=2,n=1$ and $F_1$ is the label $G_0$ itself, because the triangle $(X,F_0,F_1)$ belongs to $T$. Thus $G_0\in U$. The exception depends on the index of the label, even when distinct labels happen to have equal traces. All intervening positions and the first beyond the far run are exterior. The remaining moderate boxes use \eqref{opentest} with $W=J$, $v=1$. If $\Re X<0$ in the current fan lift, a paired $J$ is $(F_m-F_{m+1})/2$ up to sign, since making $X$ positive alternates fan signs. For the short same-row case the nonexempt contacts are excluded by values alone. In the $A$-fan the program may also use the five positions beyond each of the two immediate neighbours of $X$, since $A$ has no other marked neighbour.

\subsection{Terminal single faces}\label{face}
Use $F_0=A,F_1=Y$ in the $X$-fan, with $X$ the joint. Let $M,N$ be as in \eqref{N}, with $\Re M\ge0$. Consider $X,M$ in $[0,1]^3\times[-1,1]$, testing the two choices of ear. From \eqref{N},
\[
 N_M=\frac{(X-1)M}{(X+1)N},\qquad
 N_X=\frac{2M^2-X-X^2/2}{2(X+1)^2N}.
\]
Computation \chk{12} gives $N\ne0$, $\Re A,\Re Y>0$, $d(A),d(Y)> 0.128$ and
$|\Re N_M|+ 0.6|N_X|< 0.98$.
It uses the exterior flips, six exterior steps each way in both ear fans, and the possibility of a second run in the $X$-fan subject to Lemma~\ref{fan}. Hence $M'=1$ gives $\Re A',\Re Y'> 0.02$. Neither ear can have an active barrier. In particular, a short centre would have $d\le\cosh(0.5)-1< 0.128$, so both ears are moderate. For either ear Lemma~\ref{fan} gives $\sinh^2\alpha> 0.06^2> 0.0024$. This justifies the weaker lower bound $0.0024$ in the axial test of \chk{13}.

For the gap $m$, the far run starts at $F_{m+1}$. Use \eqref{pair} with $k=m+1$. The input $J$ is $P-R$ for a singleton and $P$ for a pair. Thus
$X'=(J'-J_M)/J_X$, $|J'|\le1$.
Fix the direction of the remote run. Computation \chk{13} tests
the far ear $A$ for this choice of direction. Starting with $X,Y$
in either order, it differentiates the $A$-fan through index eight
and verifies $\Re(\bar G G')>0$ at each possible exterior contact.
The span bound for moderate centres makes this sufficient.

For a remote singleton the finite range is $2\le m\le6$ and for a
pair it is $2\le m\le5$. Larger gaps are covered by the uniform
bounds $|X-1|\le 0.128$ and $|X'|\le 0.30$ from
Lemmas~\ref{fan} and~\ref{joint}. Interchanging the ears and
reversing the direction of the remote run covers both signs of $N$.
For a fixed direction the estimate concerns only the far ear.
This is why the change of marking in Figure~\ref{fig:marks} is
needed.

\begin{proof}[Proof of Proposition~\ref{tips}]
First we exclude parabolics among the marks. Each joint and each
non-ear of a larger polygon has marked neighbours in a
configuration forbidden at a parabolic centre by Lemma~\ref{fan}.
The end labels are nonparabolic by hypothesis. The remaining
vertices lie in single faces, where \chk{07} and \chk{12} exclude
parabolics using only the values of the labels.

By Lemmas~\ref{growth} and~\ref{outside}, every contact outside
$U$ neighbours one of the ends. Prescribe the two endpoint
velocities as above. Proposition~\ref{coordinates} realizes them
by one tangent and bounds the speeds needed at each end. The
contact estimates hold throughout the corresponding disks of
velocities, so this tangent opens all the required contacts at
once. The prescriptions also give the asserted signs of the
real-part and barrier derivatives.
\end{proof}

\subsection{The isolated edge}\label{edge}
The proof for an isolated edge must also allow one of its vertices to be a parabolic contact, as in the last case of Proposition~\ref{local}.

\begin{proof}[Proof of Lemma~\ref{aux}]
Use the two common neighbours $g,h$. They satisfy
\[
 g+h=2AX,\qquad gh=A^2+X^2,\qquad
 \delta^2:=|g-AX|^2=|(A^2-1)(X^2-1)-1|.
\]
The two marks have $\Re(C^2)\ge1/4$ by Lemma~\ref{fan}. If $\delta=0$, then $g=h=AX$, and both common neighbours have modulus one. We first handle the larger exceptional region where a common neighbour is a contact and $\delta\le1/8$. Both marks are moderate, since otherwise $|(A^2-1)(X^2-1)|\le2\sinh^2(0.5)< 0.544$.

Take $|g|=1$ and normalize as in Section~\ref{contact}, $n=1$. In the box of \chk{11}, the \textnormal{common} row of \chk{14} gives positive real parts for $X,g,h$, $A^2\ne X^2$, and modulus strictly greater than one at distances two through seven from the opposite mark in both fans. Thus only $g,h$ can be contacts there. The Jacobian of $(2AX,A^2+X^2)$ in $(A,X)$ is $4(X^2-A^2)$. Solving for $A,X$ as functions of $(g+h,gh)$ makes $g,h$ coordinates even at $g=h$. This inversion uses no division by $g-h$. With $g'=h'=1$,
\[
 A'=\frac{X(A^2-1)}{A^2-X^2},\qquad X'=\frac{A(1-X^2)}{A^2-X^2}.
\]
The same check gives $\Re A',\Re X',\Re(\bar A A'),\Re(\bar X X')>0$. This avoids assuming regularity of the projection onto two adjacent traces.

Elsewhere $\delta>0$, so $A,X$ are coordinates. Give each nonparabolic mark the velocity \eqref{move}. In particular, $X=1$ gives $\delta=1$. At this auxiliary mark set $X'=1/2$. This opens $X$ and lies inside the disk $|X'|\le 0.664$ used below. A moderate positive lift moves radially outward in the sense $\Re(\bar X X')>0$. For a short $X=\cosh(\alpha+i\beta)$ we have
\[
 \Re(\bar X X')=\frac{16}{\pi}\big((\beta^2-\alpha^2)\sinh\alpha\cosh\alpha+
 \alpha\beta\sin(2\beta)\big)>0 .
\]
At a parabolic auxiliary mark no control of its own fan is needed.

Consider a nonparabolic marked centre $A$. In a short fan Section~\ref{wind} applies to a different row. The same row can have only a common neighbour as contact. If both marks are short, allowing $u=0$ for a parabolic auxiliary mark, the formula
$g,h=AX\pm i\sqrt{1-\sinh^2u\,\sinh^2v}$ for $A=\cosh u,X=\cosh v$
gives $|g|,|h|\ge\sqrt2-\sinh^2(0.5)-0.038>1$. Here $|AX-1|\le2(\cosh(0.5)-1)$ and the root near one differs from one by less than $0.038$. If the other centre is moderate, its test below covers the common contact.

For a moderate $A$ let $g$ now denote any contact in its fan and number $G_n=X$ as in Section~\ref{contact}, $1\le n\le7$. Use $P,Q$ for the two columns of $X$ in \eqref{columns}, $K=\bk{gQ}$ and $\sigma=\sgn\Re X$ in this lift. The remaining rows of \chk{14} check
\[
 \Re\{K(\sigma e-P)\}>0\quad\text{if $X$ is moderate},\qquad
 -\Re(KP)> 0.664|e|\,|Q|\quad\text{otherwise}.
\]
The latter allows $X$ parabolic. Both imply opening. For $n=1$, $Q=AX-g$, so the exception $|Q|<1/8$ is covered above. The box and sector restrictions are those of \chk{11}. The only extra exclusions use positions other than the opposite mark in either fan. Specifically $G_{n-1},G_{n+1}$ are the neighbours of $A$ in the $X$-fan, allowing six steps beyond them on either side. The velocity is fixed before testing the contacts. This proves simultaneity.
\end{proof}

\appendix
\section{Verification of the local inequalities}\label{cert}

\subsection{Parameter domains and termination}
The computations in Table~\ref{tab:checks} all verify implications.
For each one, Sections~\ref{fans}--\ref{ends} specify a parameter
domain, necessary conditions on the configuration and the desired
conclusion. A parameter point satisfying the necessary conditions
need not arise from a Markoff map in $\bk\BQ$. Proving the
implication on this larger set suffices. The identifiers in the
table match the file prefixes in the supplement. All terminating
decimals in the inequalities denote rational numbers.

\begin{table}[htbp]
\caption{Interval computations for the local estimates. A leaf is a
terminal box. Depth is measured from the initial box at depth zero.}
\label{tab:checks}
\centering
\small
\renewcommand{\arraystretch}{1.07}
\setlength{\tabcolsep}{5pt}
\begin{tabular}{@{}lllrr@{}}
\toprule
ID & Program & Assertion & Leaves & Depth\\
\midrule
\chk{01} & \textnormal{01-descent.cjs} & Trace lower bound & 11,268 & 33 \\
\chk{02} & \textnormal{02-fans.cjs} & Runs and sector & 9,917 & 42 \\
\chk{03} & \textnormal{03-order.cjs} & Order at a face & 231,524 & 41 \\
\chk{04} & \textnormal{04-gap-two.cjs} & Two isolated inputs at gap two & 62,431 & 57 \\
\chk{05} & \textnormal{05-runs.cjs} & One isolated input & 178,396 & 30 \\
\chk{06} & \textnormal{06-pairs.cjs} & Two paired inputs & 90,019 & 27 \\
\chk{07} & \textnormal{07-interior.cjs} & Interior face & 57,642 & 34 \\
\chk{09} & \textnormal{09-sector.cjs} & Ear sector & 106,320 & 47 \\
\chk{10} & \textnormal{10-ear.cjs} & Ear contacts & 82,937 & 31 \\
\chk{11} & \textnormal{11-bridge.cjs} & Bridge contacts & 1,037,219 & 30 \\
\chk{12} & \textnormal{12-progress.cjs} & Progress at a face & 173,389 & 45 \\
\chk{13} & \textnormal{13-face.cjs} & Face contacts & 1,071,276 & 51 \\
\chk{14} & \textnormal{14-edge.cjs} & Pair and singleton & 78,195 & 26 \\
\midrule
 & & Total & 3,190,533 & 57\\
\bottomrule
\end{tabular}
\end{table}

A box is terminal if a necessary condition fails throughout it or
if the conclusion is certified on the whole box. For instance, an
exterior inequality $|F|\ge1$ excludes a box only if the upper
bound for $|F|$ is strictly less than one. Equality is allowed for a
marked label and for an exterior neighbour. Every unresolved sign
or root is retained. When neither exclusion nor certification succeeds,
the box is bisected along one coordinate into two closed boxes sharing
their dividing face. An unresolved box at a resource limit causes the
computation to fail. Induction on the subdivision tree proves coverage.
The number of leaves includes excluded boxes and overlapping parameter
domains. Neither the diameter nor the number of weak labels is truncated.

\subsection{Arithmetic enclosures}
A unit in the integer calculations denotes $2^{-p}$, with $p=40,44,48$ for \chk{01}, \chk{02}, \chk{09}, respectively, and $p=50$ otherwise. Real interval endpoints are rounded outwards. For complex disks $(z,r),(w,s)$ the product radius before centre rounding is at most $|z|s+|w|r+rs$. The reciprocal radius is at most $r/(|z|(|z|-r))$ when $|z|>r$. Two grid units suffice for truncating both components of the centre. One suffices for halving an integer centre. A denominator disk containing zero calls for further subdivision unless a value test already excludes the case. Polynomial evaluation about the disk centre uses the sum of absolute coefficient bounds times powers of the radius for the nonconstant terms, also for the derivative.

Integer square roots are bracketed by consecutive squares. For complex square roots, a disk meeting zero can be covered after taking roots by a disk about zero. Away from zero a trial centre $w\ne0$ is within $|w^2-z|/|w|$ of one root of $z$, by factoring $w^2-z$. Add $r/(2\sqrt{|z|-r})$ for variation about $z$ and use both signs when required. In the rectangular computation \chk{09} one can instead rotate the argument by a sign and take the real square root of $(|z|+\Re z)/2$, recovering the imaginary part by division. If division is inconclusive one bounds both components by $\sqrt{|z|}$.

In \chk{02} arguments are halved down to absolute value $1/4$ before the Taylor series for sine, cosine and their hyperbolic analogues are cut at degrees 17 and 16. The omitted tails are below two grid units by the factorial bound, and doubling uses interval arithmetic. For $\sin^2$ one may expand at the midpoint with second-order remainder bounded by the square of the interval radius. The circle parameter $(1+is)/(1-is)$ has derivative of modulus $2/(1+s^2)$. A floating-point square-root seed is accepted only after the bracketing inequalities have been checked in integers.

\subsection{The terminal face inequality}
We describe the verification of \chk{13} in detail to make explicit the
quantifier over velocities. For each disk pair $X,M$, equation
\eqref{N} gives both orders of the terminal pair. Write $l,r$ for the
far and near ears and $n=(r-l)/2$. For each order the values in the
gap are obtained from the $X$-fan. The remote input $J$ is the
singleton or the mean of the remote pair, as in Section~\ref{face}.
Along with each value the program propagates its $M$ and $X$ partial
derivatives by the product rule.

With $M'=1$ and $|J'|\le1$, the possible values of $X'$ are enclosed
in a disk $\mathcal D$ containing
\[
 \left\{\frac{w-J_M}{J_X}: |w|\le1\right\}.
\]
For the unbounded range of gaps one uses $\mathcal D=\{|z|\le.30\}$
by Lemma~\ref{joint}. The two directions in the $l$-fan are considered
separately. For each position $s$ whose modulus may equal one, the
computed disk of centre $z_s$ and radius $r_s$ satisfies
\[
 \bar s\,(s_M+s_X\mathcal D)\ \subseteq\
 \{z:|z-z_s|\le r_s\},\qquad \Re z_s>r_s .
\]
The strict inequality on the right places the entire disk in the
open right half-plane. In particular, for every admissible remote
velocity we have
\[
 \frac12(|s|^2)'=\Re(\bar s\,s')\ge\Re z_s-r_s>0 .
\]
The span bound excludes more distant positions. An inconclusive
division or inequality requires further subdivision unless a
value test excludes the configuration. Since the disk for each
position covers the same set of remote velocities, the conclusion
holds simultaneously at all contacts of the far ear.

\subsection{Computational supplement}
The archive \texttt{Verification\_Bowditch.zip} 
(available at https://zenodo.org/records/25243994) contains the thirteen 
programs and their reference transcripts. With Node.js~24.15.0,
\texttt{node Run.cjs} verifies the file digests, recomputes each
subdivision using integer bounds for acceptance and compares all
transcripts with the reference data. The command
\texttt{node CheckTable.cjs} checks Table~\ref{tab:checks} against the recorded counts.

\section*{Use of artificial intelligence}
OpenAI models were used in the development of the proof, the
implementation and testing of the interval computations, and the
preparation of the manuscript. The arguments and computations have
not been formalized in a proof assistant.

\end{document}